\documentclass[12pt]{article}

\usepackage[english]{babel}
\usepackage{amsmath,amssymb,amsfonts,amsthm,mathrsfs}
\usepackage[a4paper,margin=1.1in]{geometry}
\usepackage{xcolor}
\usepackage[colorlinks=true,linkcolor=blue,citecolor=blue,urlcolor=blue]{hyperref}
\usepackage{enumitem}
\setlist[enumerate]{beginpenalty=10000}
\usepackage{tikz}
\newtheorem{thm}{Theorem}[section]
\newtheorem{prop}[thm]{Proposition}
\newtheorem{lemma}[thm]{Lemma}

\newtheorem{cor}[thm]{Corollary}
\newtheorem{defi}[thm]{Definition}

\newtheorem{question}[thm]{Question}

\theoremstyle{definition}
\newtheorem{rmk}[thm]{Remark}

\newcommand{\C}{\mathbb C}

\newcommand{\R}{\mathbb R}
\newcommand{\F}{\mathbb F}
\newcommand{\Hcl}{\mathcal H}
\newcommand{\EB}{\operatorname{EB}}

\newcommand{\UCP}{\operatorname{UCP}}

\newcommand{\OMAX}{\operatorname{OMAX}}
\newcommand{\Tr}{\operatorname{Tr}}
\newcommand{\tr}{\operatorname{tr}}
\newcommand{\id}{\operatorname{id}}
\newcommand{\conv}{\operatorname{conv}}
\newcommand{\cone}{\operatorname{cone}}

\newcommand{\Span}{\operatorname{span}}

\title{Entanglement breaking maps and separable elements in $C^*$-algebras}
\author{Csenge Mikl\'os\thanks{This research was supported by the Novo Nordisk Foundation.}}
\date{}

\begin{document}

\maketitle

\begin{abstract}
A channel between matrix algebras is entanglement breaking if all its matrix amplifications take positive elements to separable elements or, equivalently, pull states back to separable states. We show that for channels between unital $C^*$-algebras neither of these two conditions implies the other. Our examples are channels between a matrix algebra and the reduced $C^*$-algebra of the free group on two generators, one in each direction.

In answer to a question of Musat and R\o rdam, we show that an entangled positive element can become separable upon enlarging just one of the two tensor factors. We also show that a channel is a point-norm limit of channels of finite Holevo form if and only if its bidual factors through an abelian von Neumann algebra by normal unital completely positive maps.
\end{abstract}

\section{Introduction}

Entanglement breaking maps between matrix algebras admit several equivalent descriptions. A completely positive map $\Phi\colon M_p(\C)\to M_q(\C)$ is entanglement breaking precisely when its matrix amplifications carry positive elements to separable elements. Equivalently, the pull-back of a state under any such amplification is zero or a positive multiple of a separable state. For unital maps the pull-backs are themselves states.

In fact, it suffices to check that the Choi matrix of $\Phi$ is separable. This is also equivalent to the existence of a Kraus decomposition with operators of rank at most one, or of a representation in Holevo form. The latter amounts to factoring $\Phi$ through a finite-dimensional abelian $C^*$-algebra by completely positive maps, which may be chosen unital if $\Phi$ is unital. One can also require that the composition of $\Phi$ with any positive map, on either side, be completely positive. These equivalences are due to Horodecki, Shor and Ruskai \cite{HSR_finite_EB}, building on the separability criterion of Horodecki, Horodecki and Horodecki \cite{HHH_separability}.

The purpose of this paper is to compare these conditions for channels between unital $C^*$-algebras. For matrices, the trace pairing identifies states with positive elements of trace one. In the absence of such an identification, do the two tests still single out the same channels? We show that neither condition implies the other. In each of our counterexamples one of the algebras is a matrix algebra. Which implication fails depends on whether it is the domain or the codomain.

A channel is a unital completely positive map. We write $\EB(A,B)$ and $\EB^+(A,B)$ for the classes of channels $\Phi\colon A\to B$ defined by pull-backs of states and images of positive elements, respectively. We compare them with the point-norm closure $\Hcl(A,B)$ of the channels of finite Holevo form, cf.\ Definitions~\ref{def_EB_classes} and~\ref{def_Holevo_class} and Theorem~\ref{thm_intro_main}.

The infinite-dimensional theory has been studied in several settings. Holevo, Shirokov and Werner \cite{HolevoShirokovWerner} considered separability and entanglement breaking channels on Hilbert spaces, and Holevo \cite{Holevo_infinite_EB} obtained an integral representation of such channels. St\o rmer \cite{Stormer_separable,Stormer_separable_II} studied separable functionals and positive maps on operator algebras. Paulsen, Todorov and Tomforde \cite{PaulsenTodorovTomforde} developed an approach via minimal and maximal operator system structures. In this setting, Li and Wu \cite{LiWu} studied approximation by finite sums of positive functionals multiplied by positive elements. They exhibited weak$^*$ entanglement breaking maps which admit no such approximation \cite[Proposition~4.10 and Example~4.11]{LiWu} and asked a related question for completely positive maps from a minimal to a maximal operator system \cite[Question~5.2]{LiWu}.

For $C^*$-algebras, Kuramochi \cite[Theorem~2]{Kuramochi} characterized $\EB$ in terms of normal extensions and abelian factorizations. He also proved that matrix amplifications suffice in the definition of $\EB$. We prove the analogous assertion for $\EB^+$ in Proposition~\ref{prop_elementwise_matrix_test}. In the composition criteria of Horodecki, Shor and Ruskai, the order now matters. Complete positivity of $\Phi\circ\theta$ for every positive map $\theta$ into $A$ characterizes $\EB$, whereas complete positivity of $\psi\circ\Phi$ for every positive map $\psi$ on $B$ characterizes $\EB^+$.

Theorem~\ref{thm_bidual_holevo_factorization} characterizes $\Hcl(A,B)$ by abelian factorization into the bidual $B^{**}$ of the codomain. In Kuramochi's characterization of $\EB(A,B)$ the second map in the factorization takes values in $B(H)$, where $B$ is faithfully represented on $H$. If $B$ has the weak expectation property (WEP), composition with a weak conditional expectation $B(H)\to B^{**}$ shows that $\Hcl(A,B)=\EB(A,B)$.

For injective $B$ this equality is due to Li and Wu \cite[Corollary~4.9]{LiWu}. Their Theorem~4.5 \cite{LiWu} implies that $\Hcl(A,B)=\EB^+(A,B)$ if $A$ is nuclear. Thus all three classes agree if $A$ is nuclear and $B$ has the WEP. We prove in Proposition~\ref{prop_bidual_EBplus} that $\EB^+$ is stable under passage to biduals for arbitrary $A$ and $B$.

Let $\F_2$ be the free group on two generators. For some $n\ge2$ we construct a channel in $\EB\setminus\EB^+$ from $M_n(\C)$ into $C_r^*(\F_2)$ (Theorem~\ref{thm_free_group_matrix_domain}). Its Choi matrix answers a question of Musat and R\o rdam \cite{MusatRordam}. It is entangled in $C_r^*(\F_2)\otimes M_n(\C)$ but becomes a finite sum of positive elementary tensors in $B(\ell^2(\F_2))\otimes M_n(\C)$. In Theorem~\ref{thm_free_group_domain} we construct a channel in $\EB^+\setminus\EB$ from $C_r^*(\F_2)$ into a matrix algebra.

Both constructions use non-extendible positive maps on $C_r^*(\F_2)$ due to Robertson and Smith \cite[Corollary~3.3]{RobertsonSmith}, following Robertson \cite{Robertson_nonextension}. The second also uses Haagerup's radial multipliers and a trace adjoint. Both examples extend to reduced group $C^*$-algebras of discrete groups containing $\F_2$.

After the preliminaries in Section~\ref{sec_preliminaries}, we treat the two factorizations in Sections~\ref{sec_basic} and~\ref{sec_state}. We compare the three classes in Section~\ref{sec_wep_nuclear} and prove their bidual stability in Section~\ref{sec_bidual}. In Section~\ref{sec_cone_intersections} we relate the question of Musat and R\o rdam to the extension of positive maps. This leads to the counterexamples in Section~\ref{sec_free_group_counterexamples} and the questions in Section~\ref{sec_open}.

\enlargethispage{5pt}
\paragraph{Acknowledgements.}
I am grateful to my supervisors, Magdalena Musat and Mikael R\o rdam, for suggesting this topic, for many helpful discussions and for comments on earlier drafts. I used OpenAI's ChatGPT for proofreading.

\section{Definitions and preliminary results}\label{sec_preliminaries}

Throughout the paper, all $C^*$-algebras are assumed to be unital. For $C^*$-algebras $A$ and $B$, we write $A\odot B$ for their algebraic tensor product and $A\otimes B$ for their minimal, or spatial, tensor product. We equip the state space $S(A)$ with the weak$^*$ topology, in which it is compact. We work in the Heisenberg picture: a channel is a unital completely positive (ucp) map between $C^*$-algebras. We denote the set of ucp maps from $A$ to $B$ by $\UCP(A,B)$. We write cp and cpc for completely positive maps and completely positive contractions, respectively. On $M_n(\C)$, we denote the identity map by $\id_n$, the unnormalized trace by $\Tr$ or $\Tr_n$, and the normalized trace by $\tr_n=n^{-1}\Tr_n$.

For a von Neumann algebra $M$ with predual $M_*$, we use both weak$^*$ and ultraweak to denote the same topology $\sigma(M,M_*)$, as in Brown and Ozawa \cite[Definition~1.3.6]{BO}. We use the universal representation when identifying $A^{**}$ with a concrete von Neumann algebra; see Brown and Ozawa \cite[Theorem~1.4.1 and the following discussion]{BO}. In particular, the weak$^*$ topology on the bidual $A^{**}$ of a unital $C^*$-algebra $A$ is $\sigma(A^{**},A^*)$, and its restriction to $A$ coincides with the weak topology $\sigma(A,A^*)$. On norm-bounded subsets of a von Neumann algebra, the ultraweak and weak operator topologies agree. In particular, a norm-bounded net that converges strongly also converges ultraweakly to the same limit.

For unital $C^*$-algebras $A$ and $B$, let $A^+\odot B^+$ denote the cone of finite sums of positive elementary tensors. Its norm closure is the cone of separable elements,
\[
    A^+\otimes B^+
    =\overline{\cone\{a\otimes b:a\in A^+,\ b\in B^+\}}
    \subseteq (A\otimes B)^+.
\]
The set of separable states is defined by
\[
    S_*(A\otimes B)
    =\overline{\conv\{\rho\otimes\sigma:
       \rho\in S(A),\ \sigma\in S(B)\}}^{\,w^*}
    \subseteq S(A\otimes B),
\]
where the closure is taken in the weak$^*$ topology. Musat and R\o rdam \cite[Proposition~3.1]{MusatRordam} identified the set of separable states with the minimal Namioka--Phelps tensor product $S(A)\otimes_* S(B)$ of the state spaces.

The equivalence of (i) and (ii) in the proposition below is due to Takesaki \cite[Theorem~IV.4.14]{Takesaki}, and the equivalence of (i) and (iii) was proved by Musat and R\o rdam \cite[Theorem~3.20]{MusatRordam}.

\begin{prop}[Takesaki, Musat--R\o rdam]\label{prop_commutative_no_entanglement}
Let $A$ and $B$ be unital $C^*$-algebras. The following conditions are equivalent:
\begin{enumerate}
    \item At least one of $A$ and $B$ is commutative.
    \item $S(A\otimes B)=S_*(A\otimes B)$.
    \item $(A\otimes B)^+=A^+\otimes B^+$.
\end{enumerate}
\end{prop}

Let $(E_{ij})_{i,j=1}^p$ be the standard matrix units of $M_p(\C)$. For a linear map $\Phi\colon M_p(\C)\to M_q(\C)$, we use the following convention for its Choi matrix \cite{Choi_cp,Jamiolkowski}:
\[
    C_\Phi=\sum_{i,j=1}^p\Phi(E_{ij})\otimes E_{ij}
    \in M_q(\C)\otimes M_p(\C).
\]

The following is a reformulation of Horodecki, Shor and Ruskai's Theorem~4 \cite{HSR_finite_EB}.

\begin{thm}[Horodecki--Shor--Ruskai, {\cite{HSR_finite_EB}}]\label{thm_HSR}
Let $\Phi\colon M_p(\C)\to M_q(\C)$ be a completely positive map, where $p,q\ge1$. The following conditions are equivalent:
\begin{enumerate}
    \item For each $k\ge1$, the map $\Phi\otimes\id_k$ sends $(M_p(\C)\otimes M_k(\C))^+$ into $M_q(\C)^+\otimes M_k(\C)^+$.
    \item The composition $\Psi\circ\Phi$ is completely positive for every $r\ge1$ and every positive map $\Psi\colon M_q(\C)\to M_r(\C)$.
    \item The Choi matrix $C_\Phi$ is separable.
    \item There are states $\rho_1,\ldots,\rho_m\in S(M_p(\C))$ and matrices $R_1,\ldots,R_m\in M_q(\C)^+$ such that $\Phi(x)=\sum_{j=1}^m\rho_j(x)R_j$ for all $x\in M_p(\C)$.
    \item The composition $\Phi\circ\Psi$ is completely positive for every $r\ge1$ and every positive map $\Psi\colon M_r(\C)\to M_p(\C)$.
    \item There are matrices $V_1,\ldots,V_s\in M_{q\times p}(\C)$ of rank at most one such that $\Phi(x)=\sum_{j=1}^sV_jxV_j^*$ for all $x\in M_p(\C)$.
    \item There are $m\ge1$, a ucp map $\alpha\colon M_p(\C)\to\C^m$, and a cp map $\beta\colon\C^m\to M_q(\C)$ such that $\Phi=\beta\circ\alpha$.
    \item For every $k\ge1$ and $\omega\in S(M_q(\C)\otimes M_k(\C))$, the functional $\omega\circ(\Phi\otimes\id_k)$ is zero or a positive multiple of a separable state on $M_p(\C)\otimes M_k(\C)$.
\end{enumerate}
If $\Phi$ is unital, then $\sum_jR_j=I_q$ in (iv), $\sum_jV_jV_j^*=I_q$ in (vi), and $\beta$ is unital in (vii). In this case, every functional in (viii) is a separable state.
\end{thm}

\begin{defi}\label{defi_eb_between_matrix_algebras}
A completely positive map between matrix algebras is called entanglement breaking if it satisfies the equivalent conditions of Theorem~\ref{thm_HSR} of Horodecki, Shor and Ruskai.
\end{defi}

For example, the completely depolarizing channel $\Lambda_n\colon M_n(\C)\to M_n(\C)$, defined by $\Lambda_n(x)=\tr_n(x)I_n$, is entanglement breaking. In contrast, no unital $^*$-homomorphism $\pi\colon M_p(\C)\to M_q(\C)$ is entanglement breaking when $p\ge2$. Indeed, Arveson's extension theorem \cite[Theorem~1.6.1]{BO} extends the inverse $\pi(M_p(\C))\to M_p(\C)$ to a ucp map $R\colon M_q(\C)\to M_p(\C)$. If $\pi$ were entanglement breaking, the Horodecki--Shor--Ruskai criterion in Theorem~\ref{thm_HSR}(ii) would imply that $(T_p\circ R)\circ\pi=T_p$ is completely positive, where $T_p$ is the transposition map on $M_p(\C)$. This is false for $p\ge2$. In particular, $\id_p$ is not entanglement breaking.

Let $T_q$ denote transposition on $M_q(\C)$. A cp map $\Phi\colon M_p(\C)\to M_q(\C)$ is called PPT if $T_q\circ\Phi$ is completely positive, or equivalently, if $(T_q\otimes\id_p)(C_\Phi)$ is positive. Every entanglement breaking map is PPT by Theorem~\ref{thm_HSR}(ii) of Horodecki, Shor and Ruskai. The diagonal pinching map $x\mapsto\sum_iE_{ii}xE_{ii}$ is both entanglement breaking and PPT. By the Peres--Horodecki criterion \cite{HHH_separability}, every PPT map is entanglement breaking for $2\times2$ and $2\times3$ systems. This fails for maps from $M_3(\C)$ to $M_3(\C)$. Indeed, Horodecki constructed a nonseparable positive element $h\in M_3(\C)\otimes M_3(\C)$ with positive partial transpose \cite{Horodecki_PPT}; the map with Choi matrix $h$ is therefore PPT but not entanglement breaking.

We now introduce the two entanglement breaking conditions considered in this paper. The state-based definition is due to Kuramochi \cite[Definition~1]{Kuramochi}. Its restriction to matrix amplifications is the weak$^*$ entanglement breaking condition of Paulsen, Todorov and Tomforde \cite[Section~6]{PaulsenTodorovTomforde}, applied to channels between $C^*$-algebras. The second condition is formulated in terms of positive elements. We chose to work with unital maps so that the pull-backs in the state-based definition are states. For nonunital cp maps one would instead require each pull-back to be zero or a positive multiple of a separable state.

\begin{defi}\label{def_EB_classes}
Let $A$ and $B$ be unital $C^*$-algebras, and let $\Phi\colon A\to B$ be a ucp map.
\begin{enumerate}
    \item The map $\Phi$ is $\EB$ if for every unital $C^*$-algebra $C$ and every $\omega\in S(B\otimes C)$, the state $\omega\circ(\Phi\otimes\id_C)$ belongs to $S_*(A\otimes C)$. The set of such maps is denoted $\EB(A,B)$.

    \item The map $\Phi$ is $\EB^+$ if for every unital $C^*$-algebra $C$ and every $x\in(A\otimes C)^+$, $(\Phi\otimes\id_C)(x)$ belongs to $B^+\otimes C^+$. The set of such maps is denoted $\EB^+(A,B)$.
\end{enumerate}
\end{defi}

We refer to (i) as the state-based condition and to (ii) as the elementwise condition.

\begin{rmk}\label{rmk_state_element_duality}
In finite dimension, states and positive elements are identified by the trace pairing. A state $\omega$ on $M_p(\C)\otimes M_q(\C)$ has the form $\omega(x)=\Tr(hx)$ for a unique density matrix $h\ge 0$ with $\Tr(h)=1$. Under this identification, separable states on $M_p(\C)\otimes M_q(\C)$ correspond exactly to trace-one elements of the cone $M_p(\C)^+\otimes M_q(\C)^+$. For channels between matrix algebras, the corresponding tests with matrix algebras $C$ are equivalent by (viii) and (i) of Theorem~\ref{thm_HSR} of Horodecki, Shor and Ruskai. There is no analogous canonical identification for general $C^*$-algebras, and the two conditions must be distinguished.
\end{rmk}

During the revision of this manuscript, OpenAI's ChatGPT suggested the following result and its proof.

\begin{prop}\label{prop_elementwise_matrix_test}
Let $\Phi\colon A\to B$ be a ucp map between unital $C^*$-algebras. Then $\Phi\in\EB^+(A,B)$ if and only if
\[
    (\Phi\otimes\id_n)\bigl((A\otimes M_n(\C))^+\bigr)\subseteq B^+\otimes M_n(\C)^+\qquad(n\ge1).
\]
\end{prop}

\begin{proof}
Only sufficiency requires proof. Suppose that the displayed inclusion holds for every $n\ge1$, and let $C$ be a unital $C^*$-algebra. For $z=\sum_{i=1}^r a_i\otimes c_i\in A\odot C$, put
\[
    u=\sum_{i,j=1}^r a_i^*a_j\otimes E_{ij}\in (A\otimes M_r(\C))^+.
\]
The map $\theta\colon M_r(\C)\to C$ defined by $\theta(E_{ij})=c_i^*c_j$ is completely positive by Choi's criterion \cite[Proposition~1.5.12]{BO}, since $[c_i^*c_j]_{i,j=1}^r$ is positive in $M_r(C)$. By assumption, $(\Phi\otimes\id_r)(u)$ is separable. Since $\id_B\otimes\theta$ is bounded and sends positive elementary tensors to positive elementary tensors, it follows that
\[
    (\Phi\otimes\id_C)(z^*z)
    =(\id_B\otimes\theta)\bigl((\Phi\otimes\id_r)(u)\bigr)
    \in B^+\otimes C^+.
\]
For $x\in(A\otimes C)^+$, choose a sequence $(z_k)$ in $A\odot C$ converging in norm to $x^{1/2}$. Then $z_k^*z_k\to x$ in norm, so the assertion follows from the norm closedness of $B^+\otimes C^+$.
\end{proof}

The corresponding assertion for $\EB$ follows from Kuramochi's theorem \cite[Theorem~2]{Kuramochi}. We recall his argument in the proof of Theorem~\ref{thm_EB_equals_EBf}.

We shall compare $\EB$ and $\EB^+$ with the following class of channels.

\begin{defi}\label{def_Holevo_class}
A channel $\Phi\colon A\to B$ has finite Holevo form if there are states $\rho_1,\ldots,\rho_m\in S(A)$ and elements $b_1,\ldots,b_m\in B^+$ such that
\[
    \Phi(a)=\sum_{j=1}^m\rho_j(a)b_j,\qquad a\in A,
    \qquad\text{and}\qquad \sum_{j=1}^m b_j=1_B.
\]
We write $\Hcl(A,B)$ for the point-norm closure of the channels of finite Holevo form.
\end{defi}

As a convention for this paper, without the requirement that the coefficients sum to $1_B$, we call the corresponding expression an \emph{unnormalized finite Holevo form}. In the literature both ``Holevo form'' and ``measure-and-prepare form'' are used for normalized channels. Li and Wu call these finite sums ``entanglement breaking'' and their point-order closure ``s-entanglement breaking'' \cite[Definition~3.2]{LiWu}. For $C^*$-algebras, the point-order topology is the point-norm topology. We use $\Hcl$ to distinguish this approximation property from the state-based class $\EB$.

\begin{rmk}\label{lemma_closed_convex}
Let $A$ and $B$ be unital $C^*$-algebras. The classes $\Hcl(A,B)$, $\EB(A,B)$ and $\EB^+(A,B)$ are convex and closed in the point-norm topology on $\UCP(A,B)$.
\end{rmk}

We record two permanence properties.

\begin{lemma}\label{lemma_composition}
Let $A,B,A',B'$ be unital $C^*$-algebras, and let $\Phi\colon A\to B$, $\alpha\colon B\to B'$ and $\beta\colon A'\to A$ be ucp maps.
\begin{enumerate}
    \item If $\Phi\in\EB(A,B)$, then $\alpha\circ\Phi\in\EB(A,B')$ and $\Phi\circ\beta\in\EB(A',B)$.
    \item If $\Phi\in\EB^+(A,B)$, then $\alpha\circ\Phi\in\EB^+(A,B')$ and $\Phi\circ\beta\in\EB^+(A',B)$.
    \item If $\Phi\in\Hcl(A,B)$, then $\alpha\circ\Phi\in\Hcl(A,B')$ and $\Phi\circ\beta\in\Hcl(A',B)$.
\end{enumerate}
\end{lemma}

\begin{proof}
For (i), pull-back under a ucp amplification is weak$^*$ continuous and sends product states to product states. For (ii), a ucp amplification preserves positivity and maps the norm-closed separable cone into the corresponding separable cone. Both arguments apply to each $C$ separately.
Finite Holevo form is preserved under composition with ucp maps on either side. Passing to point-norm limits proves (iii).
\end{proof}

The state-based condition is unchanged when the codomain is replaced by a larger unital $C^*$-algebra. We use this codomain invariance in Section~\ref{sec_state} to pass from $B(H)$ to arbitrary codomains, as in Kuramochi's proof of Theorem~2\,(i)$\Leftrightarrow$(ii) in~\cite{Kuramochi}.

\begin{lemma}[Kuramochi]\label{lemma_EB_gets_inherited}
Let $A,B,D$ be unital $C^*$-algebras with a unital inclusion $B\subseteq D$, and let $\Phi\colon A\to B$ be a ucp map. Then $\Phi\in\EB(A,B)$ if and only if $\Phi$, regarded as a map into $D$, belongs to $\EB(A,D)$.
\end{lemma}

\begin{proof}
One implication follows from Lemma~\ref{lemma_composition} applied to the inclusion $B\subseteq D$. For the converse, suppose that $\Phi\in\EB(A,D)$, let $C$ be a unital $C^*$-algebra, and let $\omega\in S(B\otimes C)$. By the inclusion $B\otimes C\subseteq D\otimes C$ and the Hahn--Banach theorem, there exists a norm-preserving extension $\widetilde\omega$ to $D\otimes C$. Since $\widetilde\omega(1)=\|\widetilde\omega\|=1$, this extension is positive and hence a state. Thus $\omega\circ(\Phi\otimes\id_C)=\widetilde\omega\circ(\Phi\otimes\id_C)$ is separable, as required.
\end{proof}

\section{Holevo approximation and bidual factorization}\label{sec_basic}

We study and characterize the class $\Hcl(A,B)$ from Definition~\ref{def_Holevo_class}. We show that admitting finite Holevo form is equivalent to admitting a factorization through a finite-dimensional abelian $C^*$-algebra, and then prove that maps in $\Hcl(A,B)$ are characterized by exact abelian factorizations into $B^{**}$. The following normalization observation allows us to work initially with approximating cp maps which need not be unital.

\begin{lemma}\label{lemma_rescale_holevo}
Every ucp map that is a point-norm limit of maps of unnormalized finite Holevo form belongs to $\Hcl(A,B)$. More precisely, the approximants $\Phi_i$ may eventually be replaced by $a\mapsto\Phi_i(1)^{-1/2}\Phi_i(a)\Phi_i(1)^{-1/2}$.
\end{lemma}

\begin{proof}
Let $\Phi$ be a ucp map that is the limit of a net of maps $(\Phi_i)$ in unnormalized finite Holevo form. Put $h_i=\Phi_i(1)$. Since $h_i\to1_B$, the elements $h_i$ are eventually invertible and $h_i^{-1/2}\to1_B$. Define $\widetilde\Phi_i\colon A\to B$ by $\widetilde\Phi_i(a)=h_i^{-1/2}\Phi_i(a)h_i^{-1/2}$, for all $a\in A$. Write $\Phi_i(a)=\sum_{k=1}^{m_i}\rho_k^{(i)}(a)B_k^{(i)}$, where the $\rho_k^{(i)}$ are states and the $B_k^{(i)}$ are positive. Conjugation replaces each coefficient $B_k^{(i)}$ by the positive element $h_i^{-1/2}B_k^{(i)}h_i^{-1/2}$. These coefficients sum to $h_i^{-1/2}\Phi_i(1)h_i^{-1/2}=1_B$, so $\widetilde\Phi_i$ has finite Holevo form. Finally, for each $a\in A$ we have
\[
\begin{aligned}
    \|\widetilde\Phi_i(a)-\Phi(a)\|
    &\le \|h_i^{-1/2}\|^2\|\Phi_i(a)-\Phi(a)\|+\|h_i^{-1/2}\Phi(a)h_i^{-1/2}-\Phi(a)\|,
\end{aligned}
\]
and both terms tend to zero.
\end{proof}

\begin{lemma}\label{lemma_holevo_finite_abelian}
Let $A$ and $B$ be unital $C^*$-algebras and let $\Phi\colon A\to B$ be a ucp map. Then $\Phi$ factors through a finite-dimensional abelian $C^*$-algebra by ucp maps if and only if $\Phi$ has finite Holevo form.
\end{lemma}

\begin{proof}
Suppose that $\Phi=\psi\circ\varphi$, where $\varphi\colon A\to\C^m$ and $\psi\colon\C^m\to B$ are ucp maps. The coordinate maps of $\varphi$ are states $\rho_1,\ldots,\rho_m$ on $A$. If $e_1,\ldots,e_m$ are the minimal projections of $\C^m$ and $b_j=\psi(e_j)$, then each $b_j$ is positive, $\sum_{j=1}^mb_j=1_B$, and $\Phi(a)=\sum_{j=1}^m\rho_j(a)b_j$ for all $a\in A$.

Conversely, given such a formula, define maps $\varphi\colon A\to \C^m$ and $\psi\colon \C^m\to B$ by $\varphi(a)=(\rho_1(a),\ldots,\rho_m(a))$, for all $a\in A$ and $\psi(\lambda_1,\ldots,\lambda_m)=\sum_{j=1}^m\lambda_jb_j$, for all $(\lambda_1,\ldots,\lambda_m)\in \C^m$. Both maps are ucp and satisfy $\Phi=\psi\circ\varphi$.
\end{proof}

\begin{lemma}\label{lemma_abelian_finite_approx}
Let $A$ and $B$ be unital $C^*$-algebras and let $\Phi\colon A\to B$ be a ucp map. If $\Phi$ factors through a unital abelian $C^*$-algebra by ucp maps, then $\Phi\in\Hcl(A,B)$.
\end{lemma}

\begin{proof}
Write $\Phi=\psi\circ\varphi$ with ucp maps $\varphi\colon A\to C(X)$ and $\psi\colon C(X)\to B$, where $X$ is a compact Hausdorff space. Let $F\subseteq A$ be finite and $\varepsilon>0$. Choose a finite open cover $U_1,\ldots,U_m$ of $X$ such that $|\varphi(a)(x)-\varphi(a)(y)|<\varepsilon/2$ whenever $a\in F$ and $x,y\in U_j$. Choose $x_j\in U_j$ and a partition of unity $h_1,\ldots,h_m$ subordinate to this cover. Define ucp maps $\alpha\colon C(X)\to\C^m$ and $\beta\colon\C^m\to C(X)$ by $\alpha(f)=(f(x_1),\ldots,f(x_m))$ for all $f\in C(X)$ and $\beta(\lambda_1,\ldots,\lambda_m)=\sum_j\lambda_jh_j$ for all $(\lambda_1,\ldots,\lambda_m)\in \C^m$. For $a\in F$ and $x\in X$ we have
\[
    |\varphi(a)(x)-(\beta\circ\alpha)(\varphi(a))(x)|
    \le\sum_{j=1}^m h_j(x)|\varphi(a)(x)-\varphi(a)(x_j)|
    \le\frac{\varepsilon}{2}.
\]
Since $\psi$ is contractive, $\psi\circ\beta\circ\alpha\circ\varphi$ approximates $\Phi$ within $\varepsilon$ on $F$. This map factors through $\C^m$, so the assertion follows from Lemma~\ref{lemma_holevo_finite_abelian}.
\end{proof}

For a unital $C^*$-algebra $A$, let $\omega_A\colon A\to C(S(A))$ be the canonical injective ucp map given by
\begin{equation}\label{eq_canonical_state_map}
    \omega_A(a)(\rho)=\rho(a),\qquad a\in A,\quad \rho\in S(A).
\end{equation}
On the self-adjoint part, this is the Kadison representation of $A_{sa}$ by continuous affine functions on $S(A)$, cf.\ Alfsen \cite[II.1.8]{Alfsen} and the discussion preceding Proposition~3.1 in Musat--R\o rdam \cite{MusatRordam}. We shall use the following factorization property of this map.

\begin{lemma}\label{lemma_universal_state_map}
Let $A$ be a unital $C^*$-algebra, let $X$ be a compact Hausdorff space, and let $\theta\colon A\to C(X)$ be ucp. There is a unital $^*$-homomorphism $\widetilde\theta\colon C(S(A))\to C(X)$ such that $\theta=\widetilde\theta\circ\omega_A$.
\end{lemma}

\begin{proof}
For $x\in X$, define $\rho_x\in S(A)$ by $\rho_x(a)=\theta(a)(x)$. The map $r\colon X\to S(A)$ given by $r(x)=\rho_x$ is weak$^*$ continuous. Hence $\widetilde\theta(f)=f\circ r$ defines a unital $^*$-homomorphism from $C(S(A))$ to $C(X)$. By \eqref{eq_canonical_state_map}, $(\widetilde\theta\circ\omega_A)(a)(x)=\rho_x(a)=\theta(a)(x)$ for all $a\in A$ and $x\in X$.
\end{proof}

The equivalences below are the unital $C^*$-algebra version of Li and Wu's Proposition~5.1 \cite{LiWu}, together with the preceding abelian approximation argument. We include the proof and the consequences for the two separability conditions.

\begin{prop}\label{prop_basic_abelian_implications}
Let $A$ and $B$ be unital $C^*$-algebras and let $\Phi\colon A\to B$ be a ucp map. The following conditions are equivalent:
\begin{enumerate}
    \item The map $\Phi$ belongs to $\Hcl(A,B)$.
    \item The map $\Phi$ is a point-norm limit of ucp maps which factor through unital abelian $C^*$-algebras by ucp maps.
    \item The map $\Phi$ is a point-norm limit of ucp maps which factor through finite-dimensional abelian $C^*$-algebras by ucp maps.
    \item For every finite set $F\subseteq A$ and every $\varepsilon>0$, there is a ucp map $\psi\colon C(S(A))\to B$ such that $\|\Phi(a)-\psi(\omega_A(a))\|<\varepsilon$ for all $a\in F$.
\end{enumerate}
Moreover, $\Hcl(A,B)\subseteq\EB(A,B)\cap\EB^+(A,B)$.
\end{prop}

\begin{proof}
Conditions (i) and (iii) are equivalent by Lemma~\ref{lemma_holevo_finite_abelian}, while Lemma~\ref{lemma_abelian_finite_approx} proves that (ii) implies (iii). The reverse implication is immediate. Condition (iv) implies (ii). Conversely, Lemma~\ref{lemma_universal_state_map} shows that every ucp factorization through a unital abelian $C^*$-algebra can be written through $C(S(A))$, so (ii) implies (iv).

To prove the last assertion, suppose first that $\Phi=\psi\circ\varphi$, where $\varphi\colon A\to D$ and $\psi\colon D\to B$ are ucp and $D$ is abelian. Let $C$ be a unital $C^*$-algebra. For $\omega\in S(B\otimes C)$, the state $\omega\circ(\psi\otimes\id_C)$ on $D\otimes C$ is separable by Takesaki's result in Proposition~\ref{prop_commutative_no_entanglement}. Composition with $\varphi\otimes\id_C$ is weak$^*$ continuous on functionals and sends product states to product states. It therefore sends separable states to separable states, which shows that $\omega\circ(\Phi\otimes\id_C)$ is separable.

Likewise, for $x\in(A\otimes C)^+$, Proposition~\ref{prop_commutative_no_entanglement} (the elementwise criterion of Musat and R\o rdam) implies that $(\varphi\otimes\id_C)(x)\in D^+\otimes C^+$. Since $\psi\otimes\id_C$ sends positive elementary tensors to positive elementary tensors and is norm continuous, it maps $D^+\otimes C^+$ into $B^+\otimes C^+$. Consequently, $(\Phi\otimes\id_C)(x)\in B^+\otimes C^+$. The assertion for point-norm limits follows from Remark~\ref{lemma_closed_convex}.
\end{proof}

For matrix algebras $A$ and $B$, either matrix test implies factorization through a finite-dimensional abelian $C^*$-algebra by Theorem~\ref{thm_HSR} of Horodecki, Shor and Ruskai. Thus all three classes agree in this case by Proposition~\ref{prop_basic_abelian_implications}.

We next relate finite Holevo approximation to exact factorization of the channel into the bidual of the codomain. It is important here to distinguish a factorization with values in $B$ from one with values in $B^{**}$.

\begin{lemma}\label{lemma_positive_partition_density}
Let $B$ be a unital $C^*$-algebra, and let $b_1,\ldots,b_m\in(B^{**})^+$ be such that $\sum_{j=1}^mb_j=1$. There are nets $c_{j,\lambda}\in B^+$ such that $\sum_{j=1}^m c_{j,\lambda}=1$ for each $\lambda$, and $c_{j,\lambda}\to b_j$ in the weak$^*$ topology on $B^{**}$ for each $j$.
\end{lemma}

\begin{proof}
By Kaplansky's density theorem \cite[Theorem~II.4.8]{Takesaki}, there exist nets of positive contractions $a_{j,\lambda}\in B$ such that $a_{j,\lambda}\to b_j$ in the strong operator topology. Set $s_{\lambda}=\sum_{j=1}^ma_{j,\lambda}$ for each $\lambda$. Then $0\le s_{\lambda}\le m\cdot 1$ and $s_{\lambda}\to 1$ in the strong operator topology. Using continuous functional calculus, let $r_{\lambda}=f(s_{\lambda})$, where $f\colon [0,\infty)\to \R$ is defined by $f(t)=\begin{cases}
    1,&0\le t\le1,\\
    t^{-1/2},&t\ge1.
\end{cases}$ 

Polynomial approximation on $[0,m]$ shows that $r_\lambda=f(s_\lambda)\to f(1)=1$ strongly. Moreover, $r_\lambda s_\lambda r_\lambda=\min(s_\lambda,1)\le1$ by functional calculus. Finally, set $c_{1,\lambda}=r_\lambda a_{1,\lambda}r_\lambda+(1-r_{\lambda}s_{\lambda}r_{\lambda})$ and $c_{j,\lambda}=r_\lambda a_{j,\lambda}r_\lambda$ for $2\le j\le m$. These elements are positive and sum to one. For each $j$, the net $(c_{j,\lambda})$ converges strongly to $b_j$ and hence, by boundedness, also ultraweakly.
\end{proof}

\begin{thm}[Bidual factorization]\label{thm_bidual_holevo_factorization}
Let $A$ and $B$ be unital $C^*$-algebras, and let $\Phi\colon A\to B$ be a ucp map. The following conditions are equivalent:
\begin{enumerate}
    \item The map $\Phi$ belongs to $\Hcl(A,B)$.
    \item There is a ucp map $\Psi\colon C(S(A))\to B^{**}$ such that $\iota_B\circ\Phi=\Psi\circ\omega_A$, where $\iota_B\colon B\to B^{**}$ is the canonical embedding.
    \item The bidual map $\Phi^{**}\colon A^{**}\to B^{**}$ factors through an abelian von Neumann algebra by normal ucp maps.
\end{enumerate}
\end{thm}

\begin{proof}
Suppose first that (i) holds, and let $\Phi_\lambda(a)=\sum_j\rho_{j,\lambda}(a)b_{j,\lambda}$ be channels of finite Holevo form converging pointwise in norm to $\Phi$. Define ucp maps $\Psi_\lambda\colon C(S(A))\to B^{**}$ by $\Psi_\lambda(f)=\sum_j f(\rho_{j,\lambda})\iota_B(b_{j,\lambda})$. By Brown and Ozawa \cite[Theorem~1.3.7]{BO}, a subnet converges to a map $\Psi\colon C(S(A))\to B^{**}$ in the point-weak$^*$ topology. Since the positive cones in all matrix levels over $B^{**}$ are weak$^*$ closed, $\Psi$ is ucp. Moreover, for every $a\in A$ we have $\Psi(\omega_A(a))=\iota_B(\Phi(a))$, which proves (ii).

Suppose now that (ii) holds. Let $\widetilde\Psi\colon C(S(A))^{**}\to B^{**}$ be the unique normal ucp extension of $\Psi$. The normal ucp maps $\widetilde\Psi\circ\omega_A^{**}$ and $\Phi^{**}$ agree on $A$, and hence on $A^{**}$ by weak$^*$ density, and thus we have $\Phi^{**}=\widetilde\Psi\circ\omega_A^{**}$. Since $C(S(A))^{**}$ is an abelian von Neumann algebra, this proves (iii).

Finally, suppose that $\Phi^{**}=\beta\circ\alpha$, where $\alpha\colon A^{**}\to M$ and $\beta\colon M\to B^{**}$ are normal ucp maps and $M$ is an abelian von Neumann algebra. Regard $M$ as $C(X)$ for a compact Hausdorff space $X$. By Lemma~\ref{lemma_abelian_finite_approx}, the map $\iota_B\circ\Phi=\beta\circ\alpha\circ\iota_A$ is the point-norm limit of channels of finite Holevo form with coefficients in $B^{**}$. By Lemma~\ref{lemma_positive_partition_density}, each such channel is the point-weak$^*$ limit of channels of finite Holevo form with coefficients in $B$. Consequently, $\Phi$ belongs to the pointwise weak closure of the channels of finite Holevo form from $A$ to $B$, since the weak$^*$ topology of $B^{**}$ restricts to the weak topology of $B$. For any finite set $\{a_1,\ldots,a_r\}\subseteq A$, the set
\[
    \bigl\{(\Theta(a_1),\ldots,\Theta(a_r)):
    \Theta\colon A\to B
    \text{ is a channel of finite Holevo form}\bigr\}
\]
is convex, and its weak closure contains $(\Phi(a_1),\ldots,\Phi(a_r))$. By the Hahn--Banach separation theorem, its weak and norm closures coincide. Hence $\Phi$ is approximable in norm on every finite subset of $A$ by channels of finite Holevo form, proving (i).
\end{proof}

\section{Matrix tests for states and abelian factorization}\label{sec_state}\label{sec_matrix_codomain}\label{sec_kuramochi}

To prove the assertion about states made after Proposition~\ref{prop_elementwise_matrix_test}, we first consider channels with matrix codomain. The resulting factorization will then be used in the finite-dimensional compression argument for Kuramochi's theorem.

Let $A$ be a unital $C^*$-algebra and $n\ge1$. We use the Choi--Jamio\l kowski correspondence in the form described in Brown and Ozawa \cite[Proposition~1.5.14]{BO}: to a linear map $\varphi\colon A\to M_n(\C)$ we associate the functional $\widehat\varphi$ on $A\otimes M_n(\C)$ given by
\[
    \widehat\varphi(a\otimes E_{ij})=\frac1n\varphi(a)_{ij},
    \qquad a\in A,\quad 1\le i,j\le n.
\]
Equivalently, $\widehat\varphi(a\otimes b)=n^{-1}\Tr(\varphi(a)b^T)$ for $a\in A$ and $b\in M_n(\C)$. With this normalization, $\widehat\varphi$ is a state whenever $\varphi$ is a ucp map.

\begin{prop}[Choi--Jamio\l kowski correspondence, {\cite[Proposition~1.5.14]{BO}}]\label{prop_hat_cp}
A linear map $\varphi\colon A\to M_n(\C)$ is completely positive if and only if $\widehat\varphi$ is a positive functional on $A\otimes M_n(\C)$.
\end{prop}

Let $\rho_H$ be the state on $M_n(\C)\otimes M_n(\C)$ defined by the density matrix
\[
    H=n^{-1}\sum_{i,j=1}^nE_{ij}\otimes E_{ij}.
\]
Thus $\rho_H(X)=\Tr(XH)$ for all $X\in M_n(\C)\otimes M_n(\C)$. The matrix $H$ is the rank-one projection onto the vector $n^{-1/2}\sum_{j=1}^n e_j\otimes e_j$, and hence
\[
    \rho_H(X)=n^{-1}\sum_{i,j=1}^n\langle X(e_i\otimes e_i),e_j\otimes e_j\rangle
\]
for all $X\in M_n(\C)\otimes M_n(\C)$.

\begin{lemma}\label{lemma_hat_max_entangled}
For every linear map $\varphi\colon A\to M_n(\C)$, one has $\widehat\varphi=\rho_H\circ(\varphi\otimes\id_n)$.
\end{lemma}

\begin{proof}
For all $a\in A$ and every matrix unit $E_{ij}\in M_n(\C)$, by the preceding formula, we have $\rho_H(\varphi(a)\otimes E_{ij})=n^{-1}\langle\varphi(a)e_j,e_i\rangle=n^{-1}\varphi(a)_{ij}$. This agrees with $\widehat\varphi(a\otimes E_{ij})$, and since the elementary tensors of the form $a\otimes E_{ij}$ span $A\otimes M_n(\C)$, we conclude that $\widehat\varphi=\rho_H\circ(\varphi\otimes\id_n)$.
\end{proof}

\begin{lemma}\label{lemma_hat_convergence}
For cp maps $\varphi_i,\varphi\colon A\to M_n(\C)$, point-norm convergence $\varphi_i\to\varphi$ is equivalent to weak$^*$ convergence $\widehat\varphi_i\to\widehat\varphi$.
\end{lemma}

\begin{proof}
Since $M_n(\C)$ is finite-dimensional, point-norm convergence is equivalent to pointwise convergence of the matrix coefficients. Every element of $A\otimes M_n(\C)$ is a finite sum of tensors $a_{ij}\otimes E_{ij}$, so this is precisely pointwise convergence of the associated functionals.
\end{proof}

The equivalence with finite Holevo approximation below is the matrix-codomain case of Li and Wu's Corollary~4.9 \cite{LiWu}, after normalizing the approximants by Lemma~\ref{lemma_rescale_holevo}. Conditions (ii) and (iv) are the matrix versions of Kuramochi's test with a maximally entangled state and his abelian factorization, respectively \cite[Theorem~2]{Kuramochi}. We include a proof using the matrix-valued functional correspondence.

\begin{thm}[Li--Wu, Kuramochi]\label{thm_matrix_EB}
Let $A$ be a unital $C^*$-algebra, let $n\ge1$, and let $\Phi\colon A\to M_n(\C)$ be a ucp map. The following conditions are equivalent:
\begin{enumerate}
    \item The map $\Phi$ belongs to $\EB(A,M_n(\C))$.
    \item The associated state $\widehat\Phi$ belongs to $S_*(A\otimes M_n(\C))$.
    \item The map $\Phi$ belongs to $\Hcl(A,M_n(\C))$.
    \item There is a ucp map $\Psi\colon C(S(A))\to M_n(\C)$ such that $\Phi=\Psi\circ\omega_A$.
\end{enumerate}
\end{thm}

\begin{proof}
By Lemma~\ref{lemma_hat_max_entangled}, $\widehat\Phi=\rho_H\circ(\Phi\otimes\id_n)$, so (i) implies (ii).

Suppose now that (ii) holds. There is a net $f_i=\sum_{k=1}^{m_i}\lambda_k^{(i)}\rho_k^{(i)}\otimes\sigma_k^{(i)}$ of convex combinations of product states which converges to $\widehat\Phi$ in the weak$^*$ topology, where $\rho_k^{(i)}\in S(A)$ and $\sigma_k^{(i)}\in S(M_n(\C))$. Write $\sigma_k^{(i)}(X)=\Tr(D_k^{(i)}X)$, with $D_k^{(i)}\ge0$ and $\Tr(D_k^{(i)})=1$. Under the hat correspondence, the product state $\rho\otimes\sigma_D$ is associated with the cp map $a\mapsto n\rho(a)D^T$. The approximating functionals therefore correspond to the cp maps
\[
    \Phi_i(a)=n\sum_{k=1}^{m_i}\lambda_k^{(i)}
                     \rho_k^{(i)}(a)(D_k^{(i)})^T,
    \qquad a\in A.
\]
These maps have unnormalized finite Holevo form and converge pointwise in norm to $\Phi$ by Lemma~\ref{lemma_hat_convergence}. By Lemma~\ref{lemma_rescale_holevo}, we may choose unital approximants, i.e., of finite Holevo form, which proves (iii).

Since $M_n(\C)^{**}=M_n(\C)$, (iii) implies (iv) by Theorem~\ref{thm_bidual_holevo_factorization}. Finally, (iv) implies (i) by Proposition~\ref{prop_basic_abelian_implications}, since $C(S(A))$ is abelian.
\end{proof}

\begin{cor}\label{cor_matrix_EB_subset_EBplus}
For every unital $C^*$-algebra $A$ and every $n\ge1$, one has
\[
    \Hcl(A,M_n(\C))=\EB(A,M_n(\C))\subseteq\EB^+(A,M_n(\C)).
\]
\end{cor}

\begin{proof}
The equality follows from Theorem~\ref{thm_matrix_EB} of Li--Wu and Kuramochi, and the inclusion from Proposition~\ref{prop_basic_abelian_implications}.
\end{proof}

By Arveson's extension theorem \cite{Arveson_subalgebras}, a matrix-valued channel on a unital $C^*$-subalgebra extends to a channel on the ambient algebra. If the original channel is entanglement breaking, we may choose the extension to be entanglement breaking as well. For operator systems in matrix algebras, the corresponding extension theorem was proved by Balasubramanian and Hotwani \cite[Theorem~1.6]{BalasubramanianHotwani}.

\begin{prop}\label{prop_extend_matrix_EB}
Let $A_0\subseteq A$ be a unital inclusion of $C^*$-algebras, and let $\Phi\in\EB(A_0,M_n(\C))$. There is a map $\widetilde\Phi\in\EB(A,M_n(\C))$ whose restriction to $A_0$ is $\Phi$.
\end{prop}

\begin{proof}
Choose a ucp map $\Psi\colon C(S(A_0))\to M_n(\C)$ such that $\Phi=\Psi\circ\omega_{A_0}$, as in Theorem~\ref{thm_matrix_EB}(iv) of Li--Wu and Kuramochi. The restriction map $r\colon S(A)\to S(A_0)$ is surjective by the Hahn--Banach extension theorem. It therefore induces an injective unital $^*$-homomorphism $r^*\colon C(S(A_0))\to C(S(A))$, given by $r^*(f)=f\circ r$ for all $f\in C(S(A_0))$. Arveson's theorem extends $\Psi\circ(r^*)^{-1}$ from $r^*(C(S(A_0)))$ to a ucp map $\widetilde\Psi\colon C(S(A))\to M_n(\C)$.

Set $\widetilde\Phi=\widetilde\Psi\circ\omega_A$. This map belongs to $\EB(A,M_n(\C))$ by Proposition~\ref{prop_basic_abelian_implications}. For $a\in A_0$, the identity $\omega_A(a)=r^*(\omega_{A_0}(a))$ implies that $\widetilde\Phi(a)=\Phi(a)$.
\end{proof}

We use the following form of Kuramochi's factorization theorem for maps into $B(H)$ \cite[Theorem~2]{Kuramochi}. His condition (iv), formulated using maximally entangled states of finite-dimensional compressions, already implies the sufficiency of matrix ancillas. We include his proof, applying Theorem~\ref{thm_matrix_EB}(iv) to the compressions.

\begin{thm}[Kuramochi]\label{thm_Kuramochi_BH}
Let $A$ be a unital $C^*$-algebra, let $H$ be a Hilbert space, and let $\Phi\colon A\to B(H)$ be ucp. The following conditions are equivalent:
\begin{enumerate}
    \item The map $\Phi$ belongs to $\EB(A,B(H))$.
    \item For each nonzero finite-rank projection $P\in B(H)$, the map $a\mapsto P\Phi(a)P$ belongs to $\EB(A,PB(H)P)$.
    \item There is a ucp map $\Psi\colon C(S(A))\to B(H)$ such that $\Phi=\Psi\circ\omega_A$.
\end{enumerate}
\end{thm}

\begin{proof}
The implication from (i) to (ii) follows from Lemma~\ref{lemma_composition}, since the map $x\mapsto PxP$ from $B(H)$ to $PB(H)P$ is ucp. Since $C(S(A))$ is abelian, (iii) implies (i) by Proposition~\ref{prop_basic_abelian_implications}.

For the implication from (ii) to (iii), we use Kuramochi's compression argument from the proof of Theorem~2, (iv)$\Rightarrow$(v), in \cite{Kuramochi}. Let $(\xi_i)_{i\in I}$ be an orthonormal basis for $H$. For a nonempty finite subset $F\subseteq I$, let $P_F$ be the orthogonal projection onto $\Span\{\xi_i:i\in F\}$. The compression $\Phi_F\colon A\to P_FB(H)P_F\cong M_{|F|}(\C)$, defined by $\Phi_F(a)=P_F\Phi(a)P_F$ for all $a\in A$, belongs to $\EB(A,P_FB(H)P_F)$ by (ii). By Kuramochi's factorization in Theorem~\ref{thm_matrix_EB}(iv), we may choose a ucp map $\Psi_F\colon C(S(A))\to P_FB(H)P_F$ such that $\Phi_F=\Psi_F\circ\omega_A$.

We may view each $\Psi_F$ as a cpc map into $B(H)$ with $\Psi_F(1)=P_F$. Since the set of completely positive contractions from $C(S(A))$ to $B(H)$ is compact in the point-ultraweak topology by Brown and Ozawa \cite[Theorem~1.3.7]{BO}, passing to a subnet, we obtain a completely positive limit $\Psi$. It is unital because $P_F\to I_H$ in the ultraweak topology. Moreover, for every $a\in A$, the elements $\Psi_F(\omega_A(a))=P_F\Phi(a)P_F$ converge in the strong operator topology, and since they are norm bounded, also in the ultraweak topology, to $\Phi(a)$. We conclude that $\Psi\circ\omega_A=\Phi$.
\end{proof}

\begin{thm}[Consequence of Kuramochi's theorem]\label{thm_EB_equals_EBf}
Let $\Phi\colon A\to B$ be a ucp map between unital $C^*$-algebras. Then $\Phi\in\EB(A,B)$ if and only if condition (i) of Definition~\ref{def_EB_classes} holds for every matrix algebra $C$.
\end{thm}

\begin{proof}
Suppose that (i) holds for every matrix algebra $C$ and represent $B$ faithfully and unitally on a Hilbert space $H$. Let $P\in B(H)$ be a projection of finite rank $n\ge1$. Identify $PB(H)P$ with $M_n(\C)$ and put $\Phi_P(a)=P\Phi(a)P$. Since $b\mapsto PbP$ is ucp, the same condition holds for $\Phi_P$, as in the proof of Lemma~\ref{lemma_composition}. In particular, the state $\widehat{\Phi_P}$ is separable by Lemma~\ref{lemma_hat_max_entangled}. Thus $\Phi_P\in\EB(A,M_n(\C))$ by Theorem~\ref{thm_matrix_EB} of Li--Wu and Kuramochi.

All finite-dimensional compressions of $\Phi$ are therefore entanglement breaking. By Kuramochi's Theorem~\ref{thm_Kuramochi_BH} and Lemma~\ref{lemma_EB_gets_inherited}, $\Phi\in\EB(A,B)$.
\end{proof}

Corollary~\ref{cor_matrix_EB_subset_EBplus} extends to maps into $B(H)$.

\begin{cor}\label{cor_BH_EB_EBplus}
For every unital $C^*$-algebra $A$ and every Hilbert space $H$, one has $\Hcl(A,B(H))=\EB(A,B(H))\subseteq\EB^+(A,B(H))$.
\end{cor}

\begin{proof}
By Theorem~\ref{thm_Kuramochi_BH} of Kuramochi, every map in $\EB(A,B(H))$ factors through $C(S(A))$. The assertion follows from Proposition~\ref{prop_basic_abelian_implications}.
\end{proof}

For general $C^*$-algebras, conditions (v) and (ii) of Theorem~\ref{thm_HSR} of Horodecki, Shor and Ruskai characterize $\EB$ and $\EB^+$, respectively.

\begin{prop}\label{prop_EB_positive_precomposition}
Let $\Phi\colon A\to B$ be a ucp map between unital $C^*$-algebras. The following conditions are equivalent:
\begin{enumerate}
\item The map $\Phi$ belongs to $\EB(A,B)$.
\item The map $\Phi\circ\theta$ is completely positive for every unital $C^*$-algebra $D$ and every positive map $\theta\colon D\to A$.
\item The map $\Phi\circ\theta$ is completely positive for every $k\ge1$ and every positive map $\theta\colon M_k(\C)\to A$.
\end{enumerate}
\end{prop}

\begin{proof}
Represent $B$ faithfully on $H$. If (i) holds, Kuramochi's Theorem~\ref{thm_Kuramochi_BH} implies that $\Phi=\Psi\circ\omega_A$ as maps into $B(H)$. For positive $\theta$, the map $\omega_A\circ\theta$ is positive with abelian codomain, hence completely positive. Thus (ii) holds. Condition (ii) clearly implies (iii).

Assume (iii). On the operator system $\omega_A(A)\subseteq C(S(A))$, define $\Psi(\omega_A(a))=\Phi(a)$. Let $k\ge1$ and suppose that $[\omega_A(a_{ij})]_{i,j=1}^k$ is positive. By definition of $\omega_A$, $[\rho(a_{ij})]\ge0$ for every state $\rho$ on $A$. Define a map $\theta\colon M_k(\C)\to A$ by $\theta(E_{ij})=a_{ij}$, and note that it is positive: for each positive scalar matrix $[t_{ij}]$ and each $\rho\in S(A)$ we have $\rho(\theta([t_{ij}]))=\sum_{i,j}t_{ij}\rho(a_{ij})=\Tr([t_{ij}]^T[\rho(a_{ij})])\ge0$, and hence $\theta([t_{ij}])$ itself is positive. By assumption, $\Phi\circ\theta$ is completely positive, so Choi's criterion \cite[Proposition~1.5.12]{BO} implies that $C_{\Phi\circ\theta}=[\Phi(a_{ij})]$ is positive. Thus, $\Psi$ is a ucp map, and Arveson's extension theorem \cite[Theorem~1.6.1]{BO} extends it to a ucp map $\widetilde\Psi\colon C(S(A))\to B(H)$. Now $\Phi=\widetilde\Psi\circ\omega_A$, and by Kuramochi's Theorem~\ref{thm_Kuramochi_BH} and his codomain-invariance Lemma~\ref{lemma_EB_gets_inherited}, we conclude that (i) holds.
\end{proof}

Positive-map criteria for separable states in operator algebras were obtained by St\o rmer \cite{Stormer_separable,Stormer_separable_II} and by Miller and Olkiewicz \cite{MillerOlkiewicz}. For the postcomposition criterion we shall use the theorem of Rahaman and Wasilewski below. We first recall its finite-dimensional counterpart due to Horodecki, Horodecki and Horodecki.

\begin{thm}[Horodecki--Horodecki--Horodecki, {\cite{HHH_separability}}]\label{thm_HHH}
Let $m,k\ge1$, and let $h\in(M_m(\C)\otimes M_k(\C))^+$. Then $h$ is separable if and only if $(\id_m\otimes\Psi)(h)\ge0$ for every positive map $\Psi\colon M_k(\C)\to M_m(\C)$.
\end{thm}

\begin{thm}[Rahaman--Wasilewski, {\cite[Corollary~4.10]{RW}}]\label{thm_RW}
Let $A$ and $B$ be unital $C^*$-algebras, and suppose that $B$ is nuclear. A self-adjoint element $x\in A\otimes B$ is separable if and only if $(\Psi\otimes\id_B)(x)\ge0$ for every finite-rank positive map $\Psi\colon A\to B$.
\end{thm}

We now turn to the counterpart of Proposition~\ref{prop_EB_positive_precomposition} for postcomposition.

\begin{prop}\label{prop_EBfp_positive_composition}
Let $A$ and $B$ be unital $C^*$-algebras and let $\Phi\colon A\to B$ be a ucp map. The following conditions are equivalent:
\begin{enumerate}
    \item The map $\Phi$ belongs to $\EB^+(A,B)$.
    \item For every unital $C^*$-algebra $B'$ and every positive map $\Psi\colon B\to B'$, the composition $\Psi\circ\Phi$ is a cp map.
    \item For every $k\ge1$ and every positive map $\Psi\colon B\to M_k(\C)$, the composition $\Psi\circ\Phi$ is a cp map.
\end{enumerate}
\end{prop}

\begin{proof}
Assume (i) and let $\Psi\colon B\to B'$ be a positive map. Fix $n\ge1$ and let $x\in(A\otimes M_n(\C))^+$. By assumption, $(\Phi\otimes\id_n)(x)\in B^+\otimes M_n(\C)^+$. The map $\Psi\otimes\id_n$ is bounded and sends positive elementary tensors to positive elementary tensors. It therefore sends this separable cone into $(B')^+\otimes M_n(\C)^+$, which is contained in $(B'\otimes M_n(\C))^+$. Thus $\Psi\circ\Phi$ is $n$-positive for every $n$.

It is immediate that (ii) implies (iii).

Assume now that (iii) holds. Fix $n\ge1$ and $x\in(A\otimes M_n(\C))^+$, and set $y=(\Phi\otimes\id_n)(x)$. For every positive map $\Psi\colon B\to M_n(\C)$ we have
\[
    (\Psi\otimes\id_n)(y)=((\Psi\circ\Phi)\otimes\id_n)(x)\ge0.
\]
Theorem~\ref{thm_RW} by Rahaman and Wasilewski therefore shows that $y\in B^+\otimes M_n(\C)^+$. Since $n$ was arbitrary, (i) follows from Proposition~\ref{prop_elementwise_matrix_test}.
\end{proof}

\section{Nuclearity and the weak expectation property}\label{sec_wep_nuclear}

We now compare the state-based and elementwise conditions under assumptions on the domain or codomain.

We use the formulation of Brown and Ozawa \cite[Exercise~2.3.14]{BO} for the weak expectation property originally introduced by Lance \cite{Lance_WEP}. Relative weak injectivity is also called weak cp complementation; see Ozawa \cite[Definition~3.1]{Ozawa_QWEP}.

\begin{defi}\label{def_WEP_approx_inj}
Let $B$ be a unital $C^*$-algebra.
\begin{enumerate}
    \item A unital inclusion $B\subseteq D$ is relatively weakly injective if there is a ucp map $E\colon D\to B^{**}$ whose restriction to $B$ is the canonical embedding $\iota_B\colon B\to B^{**}$. We call such a map a weak conditional expectation for the inclusion.
    \item We say that $B$ has the weak expectation property, or WEP, if $B$ is relatively weakly injective in $B(H)$ for a faithful unital representation $B\subseteq B(H)$. It is equivalent to require this for some or for every faithful unital representation.
    \item For a unital inclusion $B\subseteq D$ of $C^*$-algebras, an approximate conditional expectation is a net of cpc maps $E_i\colon D\to B$ such that $\|E_i(b)-b\|\to0$ for all $b\in B$. We say that $B$ is approximately injective in the sense of Musat--R\o rdam, or MR-approximately injective, if every unital inclusion $B\subseteq D$ admits such a net.
\end{enumerate}
\end{defi}

Equivalently, $B$ has the WEP if every unital inclusion $B\subseteq D$ is relatively weakly injective. Indeed, fix a faithful representation $B\subseteq B(H)$ and a weak expectation $E\colon B(H)\to B^{**}$. Arveson's extension theorem extends the representation of $B$ to a ucp map $D\to B(H)$, whose composition with $E$ fixes $B$. Conversely, apply the condition to $D=B(H)$. An approximate conditional expectation for a fixed inclusion also implies relative weak injectivity: any point-ultraweak cluster point of the cpc maps $\iota_B\circ E_i\colon D\to B^{**}$ is completely positive and fixes $B$, hence is unital. Such a cluster point exists by weak$^*$ compactness of the bounded coordinate balls.

It was observed in \cite{MusatRordam} that nuclear $C^*$-algebras are MR-approximately injective: one applies Arveson's extension theorem to the first maps in a completely positive approximation of the identity. Effros and Haagerup considered the following related extension property.

\begin{defi}[Effros--Haagerup, {\cite{Effros_Haagerup_lifting_1985}}]\label{def_EH_approx_inj}
A unital $C^*$-algebra $B$ is approximately injective in the sense of Effros--Haagerup, or EH-approximately injective, if, whenever $E_1\subseteq E_2\subseteq B(H)$ are finite-dimensional operator systems, $\phi_1\colon E_1\to B$ is a ucp map and $\varepsilon>0$, there is a ucp map $\phi_2\colon E_2\to B$ such that $\|\phi_1-\phi_2|_{E_1}\|<\varepsilon$.
\end{defi}

This is the formulation in \cite[Corollary~4.2]{Effros_Haagerup_lifting_1985}.

\begin{rmk}\label{rmk_approx_inj_relations}
For a unital $C^*$-algebra, nuclearity implies MR-approximate injectivity, which in turn implies EH-approximate injectivity and hence the WEP. The implication from EH-approximate injectivity to the WEP is due to Effros and Haagerup. Its converse fails in general; see the discussion of Kirchberg's condition (A4) by Musat and R\o rdam immediately after Definition~3.14 in \cite{MusatRordam} and \cite[Section~8]{Kirchberg_nonsemisplit}. In particular, the WEP is strictly weaker than MR-approximate injectivity.
\end{rmk}

To see that MR-approximate injectivity implies EH-approximate injectivity, represent $B$ faithfully on a Hilbert space $K$. Given finite-dimensional operator systems $E_1\subseteq E_2$ and a ucp map $\phi\colon E_1\to B$, by Arveson's theorem, $\phi$ extends to a ucp map $\widetilde\phi\colon E_2\to B(K)$. If $F_i\colon B(K)\to B$ are approximate conditional expectations, then $F_i\circ\widetilde\phi$ converges uniformly to $\phi$ on $E_1$. Since $F_i(1)\to1_B$, these maps can be made unital, for sufficiently large $i$, by conjugating with $F_i(1)^{-1/2}$, without changing the limit.

For injective codomains, the approximation results are contained in \cite[Theorem~4.6 and Corollary~4.9]{LiWu}. We treat inclusions admitting a conditional expectation or an approximate conditional expectation, and then consider codomains with the WEP.

\begin{prop}\label{prop_injective_codomain_EB_EBplus}
Let $A$ be a unital $C^*$-algebra, and let $B\subseteq B(H)$ be a unital $C^*$-algebra.
\begin{enumerate}
\item If there is a conditional expectation from $B(H)$ onto $B$, then every $\Phi\in\EB(A,B)$ has the form $\Phi=\Psi\circ\omega_A$ for a ucp map $\Psi\colon C(S(A))\to B$.
\item If the inclusion admits an approximate conditional expectation, then
\[
    \Hcl(A,B)=\EB(A,B)\subseteq\EB^+(A,B).
\]
\end{enumerate}
\end{prop}

\begin{proof}
Let $\Phi\in\EB(A,B)$. By Theorem~\ref{thm_Kuramochi_BH} of Kuramochi, its composition with the inclusion into $B(H)$ is of the form $\Theta\circ\omega_A$ for a ucp map $\Theta\colon C(S(A))\to B(H)$. If $E\colon B(H)\to B$ is a conditional expectation, then $\Psi=E\circ\Theta$ is a ucp map and $\Psi\circ\omega_A=E\circ\Phi=\Phi$.

Suppose instead that $(E_i)$ is an approximate conditional expectation. Set $\Psi_i=E_i\circ\Theta$ and $h_i=E_i(1)$. Since $h_i\to1_B$, the elements $h_i$ are eventually invertible, and $\widetilde\Psi_i(f)=h_i^{-1/2}\Psi_i(f)h_i^{-1/2}$ defines ucp maps such that $\widetilde\Psi_i\circ\omega_A\to\Phi$ pointwise in norm. By Proposition~\ref{prop_basic_abelian_implications}, we have $\Phi\in\Hcl(A,B)$. The same proposition implies the reverse inclusion and the inclusion in $\EB^+(A,B)$.
\end{proof}

\begin{thm}\label{thm_WEP_EB_EBfp}
Let $A$ and $B$ be unital $C^*$-algebras. If $B$ has the WEP, then
\[
    \Hcl(A,B)=\EB(A,B)\subseteq\EB^+(A,B).
\]
\end{thm}

\begin{proof}
Represent $B$ faithfully and unitally on $H$, and let $E\colon B(H)\to B^{**}$ be a weak expectation. If $\Phi\in\EB(A,B)$, then by Theorem~\ref{thm_Kuramochi_BH} of Kuramochi, there exists a ucp map $\Theta\colon C(S(A))\to B(H)$ such that $\Phi=\Theta\circ\omega_A$ as maps into $B(H)$. Since $E$ fixes $B$, we obtain $\iota_B\circ\Phi=(E\circ\Theta)\circ\omega_A$. Theorem~\ref{thm_bidual_holevo_factorization} therefore implies that $\Phi\in\Hcl(A,B)$. The remaining inclusions follow from Proposition~\ref{prop_basic_abelian_implications}.
\end{proof}

For nuclear domains, the converse comparison is due to Li and Wu. We first treat matrix domains, following the finite-dimensional argument in \cite[Lemma~4.3]{LiWu}.

For a linear map $\Theta\colon M_r(\C)\to B$, its Choi matrix is defined as
\[
    C_\Theta=\sum_{i,j=1}^r\Theta(E_{ij})\otimes E_{ij}\in B\otimes M_r(\C).
\]
Choi's criterion states that $\Theta$ is completely positive if and only if $C_\Theta\ge0$; see Brown and Ozawa \cite[Proposition~1.5.12]{BO}. Since the domain is finite-dimensional, the correspondence $\Theta\mapsto C_\Theta$ is a bounded linear isomorphism, and point-norm convergence of maps is equivalent to norm convergence of their Choi matrices.

\begin{lemma}\label{lemma_matrix_domain_EBfp_holevo}
Let $B$ be a unital $C^*$-algebra, and let $\Theta\colon M_r(\C)\to B$ be a ucp map. The following conditions are equivalent:
\begin{enumerate}
    \item The map $\Theta$ belongs to $\EB^+(M_r(\C),B)$.
    \item The Choi element $C_\Theta$ belongs to $B^+\otimes M_r(\C)^+$.
    \item The map $\Theta$ belongs to $\Hcl(M_r(\C),B)$.
\end{enumerate}
\end{lemma}

\begin{proof}
Since $\sum_{i,j=1}^r E_{ij}\otimes E_{ij}$ is positive and its image under $\Theta\otimes\id_r$ is $C_\Theta$, (i) implies (ii). The implication from (iii) to (i) follows from Proposition~\ref{prop_basic_abelian_implications}.

Assume now (ii), and choose finite sums $z_\lambda=\sum_{k=1}^{N_\lambda}b_{\lambda,k}\otimes d_{\lambda,k}$, with $b_{\lambda,k}\in B^+$ and $d_{\lambda,k}\in M_r(\C)^+$, which converge in norm to $C_\Theta$. Define
\[
    \Gamma_\lambda(x)=\sum_{k=1}^{N_\lambda}
                      \Tr(d_{\lambda,k}^T x)b_{\lambda,k},
    \qquad x\in M_r(\C).
\]
Then $C_{\Gamma_\lambda}=z_\lambda$. After discarding zero terms, set $\rho_{\lambda,k}(x)=\Tr(d_{\lambda,k}^Tx)/\Tr(d_{\lambda,k})$ and $c_{\lambda,k}=\Tr(d_{\lambda,k})b_{\lambda,k}$. The $\rho_{\lambda,k}$ are states and the $c_{\lambda,k}$ are positive elements. They satisfy $\Gamma_\lambda(x)=\sum_k\rho_{\lambda,k}(x)c_{\lambda,k}$ for all $x\in M_r(\C)$. Thus $\Gamma_\lambda$ has unnormalized finite Holevo form. The norm convergence of the Choi elements implies convergence of the maps $\Gamma_\lambda\to\Theta$ in the point-norm topology, and by Lemma~\ref{lemma_rescale_holevo}, we may eventually rescale them to obtain channels of finite Holevo form that converge to $\Theta$. This proves (iii).
\end{proof}

Li and Wu's Theorem~4.5 \cite{LiWu} states that, for a nuclear operator system $S$ and an Archimedean ordered $^*$-vector space $V$, a map $S\to\OMAX(V)$ is completely positive if and only if it is s-entanglement breaking. For $V=B$, the $n$th positive cone of $\OMAX(B)$ is the Archimedeanization of $B^+\odot M_n(\C)^+$, which is its norm closure $B^+\otimes M_n(\C)^+$. By Proposition~\ref{prop_elementwise_matrix_test}, a channel $\Phi\colon A\to B$ belongs to $\EB^+(A,B)$ if and only if it is completely positive as a map into $\OMAX(B)$. Their point-order closure is point-norm closure here, and Lemma~\ref{lemma_rescale_holevo} makes their approximating positive sums unital. The following theorem is therefore a specialization of their result. The proof presented here is their matrix-factorization argument in $C^*$-algebra notation.

\begin{thm}[Li--Wu, {\cite[Theorem~4.5]{LiWu}}]\label{thm_nuclear_domain_EBfp_EB}
Let $A$ and $B$ be unital $C^*$-algebras. If $A$ is nuclear, then $\EB^+(A,B)\subseteq\Hcl(A,B)$.
\end{thm}

\begin{proof}
Let $\Phi\in\EB^+(A,B)$, let $F\subseteq A$ be finite and let $\varepsilon>0$. By nuclearity, there are $r\ge1$ and ucp maps $\alpha\colon A\to M_r(\C)$ and $\beta\colon M_r(\C)\to A$ such that $\|a-(\beta\circ\alpha)(a)\|<\varepsilon/2$ for all $a\in F$. By Lemma~\ref{lemma_composition}, $\Phi\circ\beta\in\EB^+(M_r(\C),B)$. By Lemma~\ref{lemma_matrix_domain_EBfp_holevo} of Li and Wu we may therefore choose a channel $\Gamma\colon M_r(\C)\to B$ of finite Holevo form which approximates $\Phi\circ\beta$ within $\varepsilon/2$ on $\alpha(F)$.

If $\Gamma(x)=\sum_j\sigma_j(x)b_j$, then $(\Gamma\circ\alpha)(a)=\sum_j(\sigma_j\circ\alpha)(a)b_j$, so $\Gamma\circ\alpha$ also has finite Holevo form. For $a\in F$, contractivity of $\Phi$ implies that
\[
\begin{aligned}
    \|\Phi(a)-(\Gamma\circ\alpha)(a)\|
    &\le\|\Phi(a)-(\Phi\circ\beta\circ\alpha)(a)\|+\|(\Phi\circ\beta)(\alpha(a))-\Gamma(\alpha(a))\|
    <\varepsilon.
\end{aligned}
\]
Thus $\Phi\in\Hcl(A,B)$.
\end{proof}

\begin{cor}\label{cor_nuclear_domain_element_equality}
Let $A$ be a nuclear unital $C^*$-algebra, and let $B$ be any unital $C^*$-algebra. Then $\Hcl(A,B)=\EB^+(A,B)\subseteq\EB(A,B)$.
\end{cor}

\begin{proof}
This follows from Proposition~\ref{prop_basic_abelian_implications} and Li and Wu's Theorem~\ref{thm_nuclear_domain_EBfp_EB}.
\end{proof}

\begin{cor}\label{cor_nuclear_WEP_equality}
If $A$ is nuclear and $B$ has the WEP, then
\[
    \Hcl(A,B)=\EB(A,B)=\EB^+(A,B).
\]
\end{cor}

\begin{proof}
This follows from Theorem~\ref{thm_WEP_EB_EBfp} and Corollary~\ref{cor_nuclear_domain_element_equality}.
\end{proof}

The following theorem collects Proposition~\ref{prop_basic_abelian_implications}, Theorem~\ref{thm_WEP_EB_EBfp} and Corollaries~\ref{cor_nuclear_domain_element_equality} and~\ref{cor_nuclear_WEP_equality}. Theorems~\ref{thm_free_group_matrix_domain} and~\ref{thm_free_group_domain} show that the hypotheses in (ii) and (iii), respectively, cannot simply be omitted.

\begin{thm}[Comparison theorem]\label{thm_intro_main}
Let $A$ and $B$ be unital $C^*$-algebras.
\begin{enumerate}
    \item In general, the following inclusions hold:
    \[
    \begin{tikzpicture}[baseline=(H.base)]
        \node (H) at (0,0) {$\Hcl(A,B)$};
        \node[anchor=west] at (2.1,.70) {$\EB(A,B)$};
        \node[anchor=west] at (2.1,-.70) {$\EB^+(A,B)$};
        \node[rotate=28] at (1.4,.36) {$\subseteq$};
        \node[rotate=-28] at (1.4,-.36) {$\subseteq$};
    \end{tikzpicture}
    \]
    \item If $B$ has the WEP, then
    \[
        \Hcl(A,B)=\EB(A,B)\subseteq\EB^+(A,B).
    \]
    \item If $A$ is nuclear, then $\Hcl(A,B)=\EB^+(A,B)\subseteq\EB(A,B)$.
    \item If $A$ is nuclear and $B$ has the WEP, then all three classes agree, i.e.,
    \[
        \Hcl(A,B)=\EB(A,B)=\EB^+(A,B).
    \]
\end{enumerate}
\end{thm}

\section{Bidual stability}\label{sec_bidual}

We now show that finite Holevo approximation and the two entanglement breaking conditions are preserved under passage to the bidual map and restriction to the original algebras.

\begin{cor}\label{cor_H_bidual_stability}
Let $\Phi\colon A\to B$ be a ucp map between unital $C^*$-algebras. Then
$\Phi\in\Hcl(A,B)$ if and only if $\Phi^{**}\in\Hcl(A^{**},B^{**})$.
\end{cor}
\begin{proof}
Suppose first that $\Phi\in\Hcl(A,B)$. By Theorem~\ref{thm_bidual_holevo_factorization}, the map $\Phi^{**}$ factors through an abelian von Neumann algebra by normal ucp maps. Lemma~\ref{lemma_abelian_finite_approx} therefore implies that $\Phi^{**}\in\Hcl(A^{**},B^{**})$.

Conversely, suppose that $\Phi^{**}\in\Hcl(A^{**},B^{**})$. The restrictions to $A$ of its finite Holevo approximants converge pointwise in norm to $\iota_B\circ\Phi$, with coefficients in $B^{**}$. By Lemma~\ref{lemma_positive_partition_density}, each such approximant belongs to the point-weak$^*$ closure of the channels of finite Holevo form from $A$ to $B$. Hence $\Phi$ belongs to their point-weak closure, since the weak$^*$ topology of $B^{**}$ restricts to the weak topology of $B$. For each finite set $F\subseteq A$, the tuples $(\Theta(a))_{a\in F}$, with $\Theta\colon A\to B$ of finite Holevo form, constitute a convex subset of $B^F$. Its weak closure contains $(\Phi(a))_{a\in F}$, so the Hahn--Banach separation theorem implies that its norm closure does as well. Thus $\Phi$ is approximable in norm on every finite subset of $A$ by channels of finite Holevo form, and $\Phi\in\Hcl(A,B)$.
\end{proof}

\begin{prop}\label{prop_bidual_EB}
Let $A$ and $B$ be unital $C^*$-algebras, and let $\Phi\colon A\to B$ be ucp. Then
\[
    \Phi\in\EB(A,B)
    \quad\Longleftrightarrow\quad
    \Phi^{**}\in\EB(A^{**},B^{**}).
\]
\end{prop}

\begin{proof}
Represent $B$ universally on $H_u$, and identify $B\subseteq B^{**}\subseteq B(H_u)$. Kuramochi's Theorem~\ref{thm_Kuramochi_BH}, his codomain-invariance Lemma~\ref{lemma_EB_gets_inherited} and Lemma~\ref{lemma_universal_state_map} imply that $\Phi\in\EB(A,B)$ if and only if, regarded as a map into $B(H_u)$, it factors through a unital abelian $C^*$-algebra by ucp maps. The same characterization applies to $\Phi^{**}\colon A^{**}\to B^{**}$.

Suppose that $\Phi=\beta\circ\alpha$, where $\alpha\colon A\to D$ and $\beta\colon D\to B(H_u)$ are ucp maps and $D$ is an abelian $C^*$-algebra. Let $\widetilde\beta\colon D^{**}\to B(H_u)$ be the normal ucp extension of $\beta$. Since $\widetilde\beta\circ\alpha^{**}$ and $\Phi^{**}$ are normal and agree on $A$, they agree on $A^{**}$. Thus it follows that $\Phi^{**}=\widetilde\beta\circ\alpha^{**}$, which is an abelian factorization, since $D^{**}$ is abelian. Hence $\Phi^{**}\in\EB(A^{**},B^{**})$. Conversely, an abelian factorization of $\Phi^{**}$ into $B(H_u)$ restricts to one of $\Phi$, so $\Phi\in\EB(A,B)$.
\end{proof}

For $\EB^+$, Proposition~\ref{prop_elementwise_matrix_test} reduces the question to two properties of separable cones with a matrix tensor factor.

\begin{lemma}\label{lemma_matrix_intersection}
For every unital $C^*$-algebra $B$ and every $n\ge1$, one has
\[
    ((B^{**})^+\otimes M_n(\C)^+)\cap(B\otimes M_n(\C))
    =B^+\otimes M_n(\C)^+.
\]
\end{lemma}

\begin{proof}
Only the inclusion from left to right requires proof. Let $y$ belong to the left-hand side. Every positive map $\Psi\colon B\to M_n(\C)$ extends to the positive bidual map $\Psi^{**}\colon B^{**}\to M_n(\C)$. Since $y$ is separable in $B^{**}\otimes M_n(\C)$, we have $(\Psi\otimes\id_n)(y)=(\Psi^{**}\otimes\id_n)(y)\ge0$. Every such $\Psi$ has finite rank, so Theorem~\ref{thm_RW} of Rahaman and Wasilewski implies that $y\in B^+\otimes M_n(\C)^+$.
\end{proof}

\begin{lemma}\label{lemma_matrix_sep_weakstar}
Let $M$ be a von Neumann algebra and $n\ge1$. The norm-closed separable cone $M^+\otimes M_n(\C)^+$ is weak$^*$ closed in $M\otimes M_n(\C)$.
\end{lemma}

\begin{proof}
By the Krein--\v{S}mulian theorem \cite[Theorem~II.2.6(iv)]{Takesaki}, it suffices to show that $(M^+\otimes M_n(\C)^+)\cap B_1$ is weak$^*$ closed, where $B_r$ denotes the closed ball of radius $r>0$ in $M\otimes M_n(\C)$. Let $z_i$ be a net in $(M^+\otimes M_n(\C)^+)\cap B_1$ such that it converges to an element $z$ in the weak$^*$ topology. 

For a fixed $\varepsilon>0$, let $\varepsilon'=\varepsilon/3$ and $\delta=\varepsilon/(3n)$. For each $i$, choose $w_i\in M^+\odot M_n(\C)^+$ with $\|w_i-z_i\|<\varepsilon'/2$ and put $y_i=w_i/\max\{1,\|w_i\|\}$. Since $\|z_i\|\le1$, we have $\|w_i-y_i\|\le\|w_i-z_i\|$. Thus $y_i\in B_1$ and $\|z_i-y_i\|<\varepsilon'$.

Since the set $K=\{x\in M_n(\C)^+\colon\Tr(x)=1\}$ is norm compact, there exists a finite subset $\{d_1,\ldots,d_N\}\subseteq K$ such that for each $x\in K$ there exists $1\le j\le N$ such that $\| x-d_j\|<\delta$.

Write $y_i=\sum_{l=1}^{m_i}b_{i,l}\otimes c_{i,l}$, where $b_{i,l}\in M^+$ and $c_{i,l}\in K$. For each $c_{i,l}$, choose $1\le j_{i,l}\le N$ such that $\|c_{i,l}-d_{j_{i,l}}\|<\delta$, and let $\widetilde y_i=\sum_{l=1}^{m_i}b_{i,l}\otimes d_{j_{i,l}}$. Note that $-\delta I_n\le c_{i,l}-d_{j_{i,l}}\le\delta I_n$, so $-b_{i,l}\otimes\delta I_n\le b_{i,l}\otimes(c_{i,l}-d_{j_{i,l}})\le b_{i,l}\otimes\delta I_n$. Summing over $l$, we obtain $\|y_i-\widetilde y_i\|\le\delta\|\sum_{l=1}^{m_i}b_{i,l}\|\le\delta n\|y_i\|\le\varepsilon/3$. Here we used the identities $\sum_{l=1}^{m_i}b_{i,l}=(\id_M\otimes\Tr)(y_i)$ and $\|\id_M\otimes\Tr\|=n$. Hence we have $\|\widetilde y_i\|\le 1+\varepsilon/3$ and $\|z_i-\widetilde y_i\|<2\varepsilon/3$. 

Now consider the set $L=\{\sum_{j=1}^N a_j\otimes d_j\colon a_1,\ldots,a_N\in M^+\}$. For each $r>0$, the set $L\cap B_r$ is weak$^*$ compact. Indeed, the map $T\colon M^N\to M\otimes M_n(\C)$ given by $T(a_1,\ldots,a_N)=\sum_{j=1}^N a_j\otimes d_j$ is weak$^*$ continuous, as can be seen entrywise. For $w\in L\cap B_r$, write $w=T(a_1,\ldots,a_N)$ with $a_j\ge0$. Then $0\le a_j\le\sum_{k=1}^N a_k=(\id_M\otimes\Tr)(w)\le nr\,1_M$. Thus $L\cap B_r=T([0,nr\,1_M]^N)\cap B_r$, which is weak$^*$ compact by the Banach--Alaoglu theorem. 

Since $\widetilde y_i\in L\cap B_{1+\varepsilon/3}$, after passing to a subnet, we may assume that $\widetilde z\in L\cap B_{1+\varepsilon/3}$ is the weak$^*$ limit of the net $(\widetilde y_i)$. Now $z_i-\widetilde y_i$ converges to $z-\widetilde z$ in the weak$^*$ topology. Since $z_i-\widetilde y_i\in B_{2\varepsilon/3}$, and $B_r$ is weak$^*$ compact for all $r>0$, it follows that $\|z-\widetilde z\|<\varepsilon$. Since $\varepsilon>0$ was arbitrary and $\widetilde z\in L\subseteq M^+\odot M_n(\C)^+$, we conclude that $z$ is in $M^+\otimes M_n(\C)^+$.
\end{proof}

Rahaman and Wasilewski distinguish the norm-closed separable cone from the ultraweak closure of positive elementary tensor sums in a von Neumann tensor product \cite[Definition~4.1]{RW}. Lemma~\ref{lemma_matrix_sep_weakstar} shows that these two cones coincide when one factor is a matrix algebra.

\begin{prop}\label{prop_bidual_EBplus}
Let $\Phi\colon A\to B$ be a ucp map between unital $C^*$-algebras. Then
\[
    \Phi\in\EB^+(A,B)
    \quad\Longleftrightarrow\quad
    \Phi^{**}\in\EB^+(A^{**},B^{**}).
\]
\end{prop}

\begin{proof}
Suppose that $\Phi\in\EB^+(A,B)$. By Proposition~\ref{prop_elementwise_matrix_test}, it suffices to prove that $(\Phi^{**}\otimes\id_n)(x)$ is separable for $n\ge1$ and $x\in(A^{**}\otimes M_n(\C))^+$. Identify $(A\otimes M_n(\C))^{**}$ with $A^{**}\otimes M_n(\C)$. Kaplansky's density theorem \cite[Theorem~II.4.8]{Takesaki} implies that there exists a norm-bounded net $x_i\in(A\otimes M_n(\C))^+$ converging to $x$ in the strong operator topology, and therefore ultraweakly. Each $(\Phi\otimes\id_n)(x_i)$ is separable, also when regarded in $B^{**}\otimes M_n(\C)$. The map $\Phi^{**}\otimes\id_n$ is normal, so these images converge to $(\Phi^{**}\otimes\id_n)(x)$ in the ultraweak topology. Lemma~\ref{lemma_matrix_sep_weakstar}, applied to $M=B^{**}$, shows that this limit is separable.

Conversely, suppose that $\Phi^{**}\in\EB^+(A^{**},B^{**})$ and let $x\in(A\otimes M_n(\C))^+$ for some $n\ge1$. Since $\Phi^{**}$ extends $\Phi$, the element $(\Phi\otimes\id_n)(x)$ is separable in $B^{**}\otimes M_n(\C)$, and hence in $B\otimes M_n(\C)$ by Lemma~\ref{lemma_matrix_intersection}. Thus $\Phi\in\EB^+(A,B)$ by Proposition~\ref{prop_elementwise_matrix_test}.
\end{proof}

For a second application of Lemma~\ref{lemma_matrix_sep_weakstar}, we recall St\o rmer's duality between positive maps and functionals nonnegative on positive elementary tensors \cite[Lemma~1]{Stormer_separable}. In terms of the hat correspondence, the matrix-valued case takes the following form.

\begin{lemma}\label{lemma_positive_maps_hat}
Let $A$ be a unital $C^*$-algebra and $n\ge1$. A linear map $\psi\colon A\to M_n(\C)$ is positive if and only if $\widehat\psi$ is nonnegative on $A^+\otimes M_n(\C)^+$.
\end{lemma}

\begin{proof}
Recall that $\widehat\psi(a\otimes b)=n^{-1}\Tr(\psi(a)b^T)$. If $\psi$ is positive, then for $a\in A^+$ and $b\in M_n(\C)^+$ both $\psi(a)$ and $b^T$ are positive. Hence $\widehat\psi(a\otimes b)\ge0$. By continuity, $\widehat{\psi}$ is nonnegative on the whole closed separable cone.

Conversely, suppose that $\widehat\psi$ is nonnegative on $A^+\otimes M_n(\C)^+$. For $a\in A^+$ and $v\in\C^n$, set $p_v=\overline v\,\overline v^{\,*}$. Since $p_v\ge0$ and $p_v^T=vv^*$, we have $n^{-1}v^*\psi(a)v=\widehat\psi(a\otimes p_v)\ge0$. This holds for every $v$, so $\psi(a)\ge0$ and $\psi$ is positive.
\end{proof}

We use Lemmas~\ref{lemma_matrix_sep_weakstar} and~\ref{lemma_positive_maps_hat} to prove the following analogue of Brown and Ozawa's Corollary~1.6.3 \cite{BO} for positive maps on von Neumann algebras.

\begin{cor}\label{cor_normal_positive_approximation}
Let $M$ be a von Neumann algebra and $n\ge1$. Every positive map $\varphi\colon M\to M_n(\C)$ is a point-norm limit of normal positive maps. If $\varphi$ is unital, the approximating maps may be chosen unital. If $\varphi$ is contractive, they may be chosen contractive.
\end{cor}
\begin{proof}
Put $X=M\otimes M_n(\C)$ and $C=M^+\otimes M_n(\C)^+$, and let $K\subseteq X^*$ be the cone of normal self-adjoint functionals that are nonnegative on $C$. By Lemma~\ref{lemma_positive_maps_hat}, these are precisely the functionals $\widehat\psi$ associated with normal positive maps $\psi\colon M\to M_n(\C)$, since normality of the correspondence can be checked entrywise.

Suppose that $\widehat\varphi$ does not belong to the weak$^*$ closure of $K$. By the Hahn--Banach separation theorem, there is a self-adjoint $x\in X$ such that $f(x)\ge0$ for every $f\in K$, while $\widehat\varphi(x)<0$. Since $C$ is ultraweakly closed by Lemma~\ref{lemma_matrix_sep_weakstar}, another application of the separation theorem implies that $x\in C$. This contradicts Lemma~\ref{lemma_positive_maps_hat}. Thus there is a net of normal positive maps $\varphi_i$ such that $\widehat{\varphi_i}\to\widehat\varphi$ in the weak$^*$ topology. The argument in the proof of Lemma~\ref{lemma_hat_convergence} shows that $\varphi_i\to\varphi$ in the point-norm topology.

If $\varphi$ is unital, we may normalize the $\varphi_i$ as in the proof of Lemma~\ref{lemma_rescale_holevo}, since conjugation preserves both positivity and normality. If $\varphi$ is contractive, replace $\varphi_i$ by $\varphi_i/\max\{1,\|\varphi_i(1_M)\|\}$. Since $\|\varphi_i\|=\|\varphi_i(1_M)\|$ and $\varphi_i(1_M)\to\varphi(1_M)$, these maps are normal positive contractions and still converge pointwise in norm to $\varphi$.
\end{proof}

\begin{cor}\label{cor_normal_positive_postcomposition}
Let $A$ be a unital $C^*$-algebra, let $M$ be a von Neumann algebra, and let $\Phi\colon A\to M$ be a ucp map. Then $\Phi\in\EB^+(A,M)$ if and only if $\psi\circ\Phi$ is completely positive for every $k\ge1$ and every normal positive map $\psi\colon M\to M_k(\C)$.
\end{cor}

\begin{proof}
The forward implication follows from Proposition~\ref{prop_EBfp_positive_composition}. Conversely, fix $k\ge1$ and let $\psi\colon M\to M_k(\C)$ be positive. By Corollary~\ref{cor_normal_positive_approximation}, there are normal positive maps $\psi_i$ converging to $\psi$ in the point-norm topology. By assumption, each $\psi_i\circ\Phi$ is completely positive, so their point-norm limit $\psi\circ\Phi$ is also completely positive. Proposition~\ref{prop_EBfp_positive_composition} now implies that $\Phi\in\EB^+(A,M)$.
\end{proof}

\section{Cone intersections and positive extensions}\label{sec_cone_intersections}

For unital inclusions $A_0\subseteq A$ and $B_0\subseteq B$, every extension of an entangled state on $A_0\otimes B_0$ to $A\otimes B$ is entangled, as observed by Musat and R\o rdam \cite[Proposition~3.10]{MusatRordam}. Their question for positive elements is whether one always has
\[
    A_0^+\otimes B_0^+=(A^+\otimes B^+)\cap(A_0\otimes B_0).
\]
Musat and R\o rdam proved this equality when $A_0$ and $B_0$ are approximately injective \cite[Proposition~3.15(ii)]{MusatRordam}. Their proof only requires that the two inclusions admit approximate conditional expectations. When one tensor factor is nuclear, the intersection problem can also be studied through Rahaman and Wasilewski's separability criterion \cite[Corollary~4.10]{RW}. We first consider intersections with bidual cones, and then relate the case of a matrix tensor factor to the extension of positive maps.

\begin{prop}\label{prop_bidual_cone_intersection}
Let $A$ and $B$ be unital $C^*$-algebras. Suppose that the canonical algebraic map $A^{**}\odot B^{**}\to(A\otimes B)^{**}$ is continuous with respect to the minimal tensor norm. Then $A^+\otimes B^+=((A^{**})^+\otimes(B^{**})^+)\cap(A\otimes B)$.
\end{prop}

\begin{proof}
The inclusion from left to right is immediate. Set $C=A^+\otimes B^+$, and take weak$^*$ closures in $(A\otimes B)^{**}$. We show that the image of $(A^{**})^+\otimes(B^{**})^+$ under the canonical map is contained in $\overline C^{\,w^*}$.

Let $a^{**}\in(A^{**})^+$ and $b^{**}\in(B^{**})^+$. By Kaplansky's density theorem, there are bounded nets $(a_i)\subseteq A^+$ and $(b_j)\subseteq B^+$ which converge to $a^{**}$ and $b^{**}$, respectively, in the weak$^*$ topology. Hence, for each $i$, the net $a_i\otimes b_j$ converges to $a_i\otimes b^{**}$ in the weak$^*$ topology, so $a_i\otimes b^{**}\in\overline C^{\,w^*}$. Taking the weak$^*$ limit in $i$, it follows that $a^{**}\otimes b^{**}\in\overline C^{\,w^*}$. The same holds for finite sums of such tensors, that is, the elements in $(A^{**})^+\odot(B^{**})^+$. By the assumed continuity with respect to the minimal tensor norm, it follows that $(A^{**})^+\otimes(B^{**})^+\subseteq\overline C^{\,w^*}$, since the latter cone is also norm closed.

If $x$ belongs to $((A^{**})^+\otimes(B^{**})^+)\cap(A\otimes B)$, its image under the canonical map is therefore in $\overline C^{\,w^*}$. Since this map agrees with the canonical embedding on $A\otimes B$, we obtain $x\in\overline C^{\,w^*}\cap(A\otimes B)$. The cone $C$ is norm closed and convex, and hence weakly closed in $A\otimes B$. Since the weak$^*$ topology on $(A\otimes B)^{**}$ restricted to $A\otimes B$ is exactly the weak topology, it follows that $\overline C^{\,w^*}\cap(A\otimes B)=C$, proving the reverse inclusion.
\end{proof}

The continuity assumption in Proposition~\ref{prop_bidual_cone_intersection} is not automatic. Following Archbold and Batty \cite{ArchboldBatty}, a $C^*$-algebra $A$ has \emph{property $C$} if, for every $C^*$-algebra $B$, the canonical map $A^{**}\odot B^{**}\to(A\otimes B)^{**}$ is continuous for the minimal tensor norm, or equivalently, extends to an isometric embedding $A^{**}\otimes B^{**}\to(A\otimes B)^{**}$. Kirchberg showed that property $C$ is equivalent to exactness; see \cite[Section~9.3]{BO}. Thus non-exact $C^*$-algebras do not satisfy this continuity condition for every $B$. For example, if $G$ is a discrete non-exact group, then $C_r^*(G)$ is not exact and does not have property $C$.

Two related conditions are obtained by taking the bidual of only one factor. Property $C'$ requires the canonical map $A\odot B^{**}\to(A\otimes B)^{**}$ to be min-continuous for every $B$, while property $C''$ requires the same of $A^{**}\odot B\to(A\otimes B)^{**}$. Kirchberg's results identify property $C$, property $C'$ and exactness; see again \cite[Section~9.3]{BO}. Property $C$ implies property $C''$, and Effros and Haagerup proved that property $C''$ is equivalent to local reflexivity \cite[Theorem~5.1]{Effros_Haagerup_lifting_1985}. In particular, exactness implies local reflexivity.

\begin{rmk}\label{rmk_exact_codomain_bidual_descent}
When $B$ is exact, the reverse implication in Proposition~\ref{prop_bidual_EBplus} also follows from Proposition~\ref{prop_bidual_cone_intersection}. Indeed, let $\Phi\colon A\to B$ be a ucp map such that $\Phi^{**}\in\EB^+(A^{**},B^{**})$.
For a unital $C^*$-algebra $C$ and $x\in(A\otimes C)^+$, regard $x$ as an element of $(A^{**}\otimes C^{**})^+$. It follows that $(\Phi\otimes\id_C)(x)$ is separable in $B^{**}\otimes C^{**}$. Since $B$ is exact, property $C$ and Proposition~\ref{prop_bidual_cone_intersection} imply that it is separable in $B\otimes C$.
\end{rmk}

The following proposition combines the bidual intersection equality with weak expectations. In particular, the relative weak injectivity hypotheses hold when both smaller algebras have the WEP.

\begin{prop}\label{prop_subalgebra_WEP_cone_intersection}
Let $A_0\subseteq A$ and $B_0\subseteq B$ be unital inclusions. Suppose that both inclusions are relatively weakly injective and that the canonical map $A_0^{**}\odot B_0^{**}\to(A_0\otimes B_0)^{**}$ is continuous with respect to the minimal tensor norm. Then $A_0^+\otimes B_0^+=(A^+\otimes B^+)\cap(A_0\otimes B_0)$.
\end{prop}

\begin{proof}
By relative weak injectivity, there exist ucp maps $E_A\colon A\to A_0^{**}$ and $E_B\colon B\to B_0^{**}$ which fix $A_0$ and $B_0$, respectively. If $x\in(A^+\otimes B^+)\cap(A_0\otimes B_0)$, then $(E_A\otimes E_B)(x)=x$. Since $E_A\otimes E_B$ preserves positive elementary tensors, continuity implies that
\[
    (E_A\otimes E_B)(A^+\otimes B^+)\subseteq (A_0^{**})^+\otimes (B_0^{**})^+.
\]
Proposition~\ref{prop_bidual_cone_intersection} therefore shows that $x\in A_0^+\otimes B_0^+$. The opposite inclusion always holds.
\end{proof}

Since nuclearity implies both the WEP and property $C$, we obtain the following consequence.

\begin{cor}\label{cor_nuclear_WEP_cone_intersection}
Let $A_0\subseteq A$ and $B_0\subseteq B$ be unital inclusions. If the inclusion $A_0\subseteq A$ is relatively weakly injective and $B_0$ is nuclear, then $A_0^+\otimes B_0^+=(A^+\otimes B^+)\cap(A_0\otimes B_0)$. In particular, this holds when $A_0$ has the WEP and $B_0$ is nuclear.
\end{cor}

For a matrix tensor factor $M_n(\C)$, the intersection equality of Musat and R\o rdam thus holds whenever $A_0$ has the WEP, by Corollary~\ref{cor_nuclear_WEP_cone_intersection}. To examine the role of this hypothesis, we reformulate the equality as an extension problem for positive maps into $M_n(\C)$. We first record an elementary order-unit property.

\begin{lemma}\label{lemma_order_unit_sep_cone}
Let $A$ be a unital $C^*$-algebra and $n\ge1$. Then
\[
    ((A\otimes M_n(\C))_{sa},\ A^+\otimes M_n(\C)^+,\ 1_A\otimes I_n)
\]
is an Archimedean order-unit space. Moreover, $1_A\otimes I_n$ is an interior point of the cone $A^+\odot M_n(\C)^+$ in the norm topology of $(A\otimes M_n(\C))_{sa}$.
\end{lemma}

\begin{proof}
Set $e=1_A\otimes I_n$. If $a\in A_{sa}$ and $h\in M_n(\C)_{sa}$, then $\|a\|\|h\|e\pm a\otimes h$ belongs to $A^+\odot M_n(\C)^+$. Indeed, it is half the sum of the positive elementary tensors $(\|a\|1_A\pm a)\otimes(\|h\|I_n+h)$ and $(\|a\|1_A\mp a)\otimes(\|h\|I_n-h)$. Since $M_n(\C)$ is finite-dimensional, there is a constant $C_n$ such that every $x\in(A\otimes M_n(\C))_{sa}$ admits an expression $x=\sum_j a_j\otimes h_j$ with self-adjoint factors and $\sum_j\|a_j\|\|h_j\|\le C_n\|x\|$. It follows that $e\pm x\in A^+\odot M_n(\C)^+$ whenever $\|x\|<C_n^{-1}$. Thus $e$ is an order unit and is interior to the finite-sum cone. The closed cone $A^+\otimes M_n(\C)^+$ is Archimedean because it is norm closed.
\end{proof}

\begin{lemma}[Paulsen--Tomforde, {\cite[Corollary~2.15]{PaulsenTomforde}}]\label{lemma_order_unit_extension}
Let $E\subseteq F$ be Archimedean order-unit spaces with the same order unit, and suppose that $E^+=F^+\cap E$. Every positive linear functional on $E$ extends to a positive linear functional on $F$.
\end{lemma}

We can now reformulate the intersection problem for a matrix tensor factor.

\begin{prop}\label{prop_positive_extension_cone_intersection}
Let $A_0\subseteq A$ be a unital inclusion of $C^*$-algebras and $n\ge1$. Then
\[
    A_0^+\otimes M_n(\C)^+
    =(A^+\otimes M_n(\C)^+)\cap(A_0\otimes M_n(\C))
\]
if and only if every positive map $\Psi\colon A_0\to M_n(\C)$ has a positive extension to $A$.
\end{prop}

\begin{proof}
Suppose first that every positive map $A_0\to M_n(\C)$ extends positively to $A$, and let $x\in(A^+\otimes M_n(\C)^+)\cap(A_0\otimes M_n(\C))$. Given a positive map $\Psi\colon A_0\to M_n(\C)$, choose a positive extension $\widetilde\Psi\colon A\to M_n(\C)$. Since $x$ is separable in $A\otimes M_n(\C)$, we have $(\Psi\otimes\id_n)(x)=(\widetilde\Psi\otimes\id_n)(x)\ge0$. By Theorem~\ref{thm_RW} of Rahaman and Wasilewski, it follows that $x\in A_0^+\otimes M_n(\C)^+$, proving the nontrivial inclusion.

Conversely, suppose that the cone equality holds, and let $\Psi\colon A_0\to M_n(\C)$ be positive. By Lemma~\ref{lemma_positive_maps_hat} (St\o rmer's positive-map duality), the functional $\widehat\Psi$ is nonnegative on $A_0^+\otimes M_n(\C)^+$. By the assumed cone equality and Lemma~\ref{lemma_order_unit_sep_cone}, we may apply Paulsen and Tomforde's extension theorem (Lemma~\ref{lemma_order_unit_extension}) to the restriction of $\widehat\Psi$ to the self-adjoint part of $A_0\otimes M_n(\C)$. Extending the resulting real functional by complex linearity, we obtain an extension of $\widehat\Psi$ to $A\otimes M_n(\C)$ which is nonnegative on $A^+\otimes M_n(\C)^+$. The corresponding map $\widetilde\Psi\colon A\to M_n(\C)$ is positive by Lemma~\ref{lemma_positive_maps_hat} (St\o rmer's positive-map duality), and agrees with $\Psi$ on $A_0$.
\end{proof}

Taking $B_0=B=M_n(\C)$ in Corollary~\ref{cor_nuclear_WEP_cone_intersection} and applying Proposition~\ref{prop_positive_extension_cone_intersection}, we obtain the following extension result. We include a direct proof.

\begin{cor}\label{cor_positive_extension_nuclear}
Let $A_0\subseteq A$ be a relatively weakly injective unital inclusion. Then every positive map from $A_0$ to $M_n(\C)$ extends positively to $A$, for every $n\ge1$. In particular, this holds for every unital inclusion when $A_0$ has the WEP.
\end{cor}

\begin{proof}
Choose a ucp map $E\colon A\to A_0^{**}$ which fixes $A_0$. If $\Psi\colon A_0\to M_n(\C)$ is positive, then its bidual $\Psi^{**}\colon A_0^{**}\to M_n(\C)$ is also positive. The composition $\Psi^{**}\circ E$ is the required extension.
\end{proof}

For operator subsystems of matrix algebras, Chiribella, Davidson, Paulsen and Rahaman \cite{CDPR_extendibility_of_positive_maps} showed that positive extensions need not exist. St\o rmer proved an extension theorem for mapping-cone-positive maps on real operator systems \cite[Theorem~1]{Stormer_extension_positive_maps}. This hypothesis is stronger than ordinary positivity on the subsystem, as explained by Chiribella, Davidson, Paulsen and Rahaman \cite[Introduction and Theorem~3.2]{CDPR_extendibility_of_positive_maps}.

\section{Counterexamples from positive maps}\label{sec_free_group_counterexamples}

Musat and R\o rdam \cite{MusatRordam} asked whether an entangled positive element can become separable upon enlarging one of the tensor factors. Starting from a single non-extendible positive map, we construct such an element as the Choi matrix of a channel in $\EB\setminus\EB^+$.

\begin{prop}\label{prop_nonextension_counterexamples}
Let $A\subseteq D$ be a unital inclusion, and suppose that a positive map $A\to M_n(\C)$ has no positive extension to $D$. Then:
\begin{enumerate}
\item There is an invertible element $x\in(D^+\odot M_n(\C)^+)\cap(A\otimes M_n(\C))$ which does not belong to $A^+\otimes M_n(\C)^+$.
\item There is a ucp map $\Phi\colon M_n(\C)\to A$ in $\EB(M_n(\C),A)\setminus\EB^+(M_n(\C),A)$. Regarded as a map into $D$, it has finite Holevo form.
\end{enumerate}
\end{prop}

\begin{proof}
By Proposition~\ref{prop_positive_extension_cone_intersection}, there exists an element $x_0$ in $(D^+\otimes M_n(\C)^+)\cap(A\otimes M_n(\C))$, but outside $A^+\otimes M_n(\C)^+$. Put $e=1_A\otimes I_n$. Since the latter cone is norm closed, $x=x_0+\delta e$ remains outside it for sufficiently small $\delta>0$. Choose $w\in D^+\odot M_n(\C)^+$ sufficiently close to $x_0$. By Lemma~\ref{lemma_order_unit_sep_cone}, $\delta e+x_0-w$ also belongs to $D^+\odot M_n(\C)^+$. Hence $x=w+(\delta e+x_0-w)$ belongs to this finite-sum cone. Since $x\ge\delta e$, it is invertible, proving (i).

Set $h=(\id_A\otimes\Tr)(x)\ge n\delta1_A$ and $y=(h^{-1/2}\otimes I_n)x(h^{-1/2}\otimes I_n)$. Conjugation by $h^{-1/2}\otimes I_n$ and its inverse preserve all the relevant separable cones, and thus $y$ is in $D^+\odot M_n(\C)^+$, is not separable in $A\otimes M_n(\C)$, and satisfies $(\id_A\otimes\Tr)(y)=1_A$. By Choi's criterion \cite[Proposition~1.5.12]{BO}, there exists a cp map $\Phi\colon M_n(\C)\to A$ with $C_\Phi=y$. Note that $\Phi$ is unital since $\Phi(I_n)=\sum_{i=1}^n\Phi(E_{ii})=(\id_A\otimes\Tr)(y)=1_A$. By the matrix-domain case of Li and Wu's approximation result (Lemma~\ref{lemma_matrix_domain_EBfp_holevo}), $\Phi$ does not belong to $\EB^+(M_n(\C),A)$, but it does belong to $\EB^+(M_n(\C),D)$.

Write $y=\sum_j d_j\otimes q_j$ with $d_j\in D^+$ and $q_j\in M_n(\C)^+$. Then $\Phi(a)=\sum_j\Tr(q_j^Ta)d_j$. Absorbing $\Tr(q_j)$ into $d_j$ and discarding zero terms expresses $\Phi$, with codomain $D$, in finite Holevo form; the coefficients sum to one because $\Phi$ is unital. By Proposition~\ref{prop_basic_abelian_implications}, this map belongs to $\EB(M_n(\C),D)$, and by Kuramochi's codomain-invariance Lemma~\ref{lemma_EB_gets_inherited}, it follows that $\Phi\in\EB(M_n(\C),A)$.
\end{proof}

\begin{rmk}\label{rmk_elementwise_codomain_change}
The Choi matrix of the channel $\Phi$ in Proposition~\ref{prop_nonextension_counterexamples} is itself an example of the kind sought by Musat and R\o rdam. It is entangled in $A\otimes M_n(\C)$ and separable in $D\otimes M_n(\C)$. Thus enlarging the codomain from $A$ to $D$ can change whether $\Phi$ belongs to $\EB^+$. By Kuramochi's Lemma~\ref{lemma_EB_gets_inherited}, membership in $\EB$ is independent of this choice.
\end{rmk}

Robertson constructed a non-extendible positive map on $C_r^*(\F_2)$ \cite{Robertson_nonextension}. Robertson and Smith obtained matrix-valued examples of any prescribed finite degree of positivity. Related non-extension results for other discrete groups were obtained by Jolissaint and Valette \cite[Section~2.4]{JolissaintValette}.

\begin{thm}[Robertson--Smith, {\cite[Corollary~3.3]{RobertsonSmith}}]\label{thm_RobertsonSmith_nonextension}
For every $k\ge1$, there are an integer $n=n(k)\ge2$ and a unital $k$-positive map $\Psi\colon C_r^*(\F_2)\to M_n(\C)$ which has no positive extension to $B(\ell^2(\F_2))$.
\end{thm}

\begin{cor}\label{cor_free_group_cone_failure}
For some $n\ge2$, setting $A=C_r^*(\F_2)$ and $D=B(\ell^2(\F_2))$, one has
\[
 A^+\otimes M_n(\C)^+
 \subsetneq(D^+\otimes M_n(\C)^+)\cap(A\otimes M_n(\C)).
\]
Moreover, there is an invertible element in $(D^+\odot M_n(\C)^+)\cap(A\otimes M_n(\C))$ that is not separable in $A\otimes M_n(\C)$.
\end{cor}

\begin{proof}
Apply Proposition~\ref{prop_nonextension_counterexamples}(i) to the positive map supplied by Robertson and Smith's Theorem~\ref{thm_RobertsonSmith_nonextension}, with $k=1$.
\end{proof}

Thus both intersection equalities discussed by Musat and R\o rdam after Proposition~3.15 in \cite{MusatRordam} fail for the same element, even when one tensor factor is a matrix algebra.

The matrix-domain counterexample passes to any larger algebra in which the inclusion is relatively weakly injective, in the sense of Definition~\ref{def_WEP_approx_inj}.

\begin{thm}\label{thm_free_group_matrix_domain}
There exist $n\ge2$ and a ucp map $\Phi\colon M_n(\C)\to C_r^*(\F_2)$ such that $\Phi$ is $\EB$ but not $\EB^+$. The same assertion, with the same $n$, holds with $C_r^*(\F_2)$ replaced by any unital $C^*$-algebra $B$ containing a relatively weakly injective unital copy of $C_r^*(\F_2)$. For each such $B$,
\[
    \Hcl(M_n(\C),B)=\EB^+(M_n(\C),B)\subsetneq\EB(M_n(\C),B).
\]
\end{thm}

\begin{proof}
The first assertion is Proposition~\ref{prop_nonextension_counterexamples}(ii), applied to Robertson and Smith's Theorem~\ref{thm_RobertsonSmith_nonextension}. Write $A=C_r^*(\F_2)$ and let $i\colon A\to B$ be a relatively weakly injective unital inclusion. Choose a ucp map $E\colon B\to A^{**}$ with $E\circ i=\iota_A$. By Lemma~\ref{lemma_composition}, $i\circ\Phi$ belongs to $\EB(M_n(\C),B)$. Since $M_n(\C)^{**}=M_n(\C)$, we have $E\circ i\circ\Phi=\iota_A\circ\Phi=\Phi^{**}$. If $i\circ\Phi$ belonged to $\EB^+(M_n(\C),B)$, then $\Phi^{**}$ would belong to $\EB^+(M_n(\C),A^{**})$ by the same lemma. By Proposition~\ref{prop_bidual_EBplus} this would imply that $\Phi\in\EB^+(M_n(\C),A)$, a contradiction.

The equality follows from the matrix-domain case of Li and Wu's result in Lemma~\ref{lemma_matrix_domain_EBfp_holevo}. The inclusion follows from Proposition~\ref{prop_basic_abelian_implications}, and the constructed map makes it strict.
\end{proof}

For a matrix codomain the inclusion is reversed. By Corollary~\ref{cor_matrix_EB_subset_EBplus}, for every unital $C^*$-algebra $A$ and every $n\ge1$,
\[
    \Hcl(A,M_n(\C))=\EB(A,M_n(\C))\subseteq\EB^+(A,M_n(\C)).
\]
The inclusion is an equality when $n=1$, and also for every $n$ when $A$ is nuclear, by Corollary~\ref{cor_nuclear_WEP_equality}. We shall see that it is strict for $A=C_r^*(\F_2)$ and some $n\ge2$. Thus the nuclearity assumption in Theorem~\ref{thm_nuclear_domain_EBfp_EB} of Li and Wu cannot be omitted, even for a matrix codomain.

We first regularize the non-extendible map so that its coordinate functionals have densities in the reduced group algebra. This uses Haagerup's results from \cite{Haagerup_MAP}, including the argument in the proof of \cite[Theorem~3.1, (1)$\Rightarrow$(2)]{Haagerup_MAP}.

\begin{lemma}[Haagerup regularization]\label{lemma_haagerup_coordinate_densities}
Let $A=C_r^*(\F_2)$, let $\tau$ be its canonical trace, and write $\lambda_g$ for the left regular unitary associated with $g\in\F_2$. For $t>0$, let $P_t\colon A\to A$ be the ucp map determined by $P_t(\lambda_g)=e^{-t|g|}\lambda_g$, where $|g|$ is the standard word length. If $\Psi_0\colon A\to M_m(\C)$ is a bounded linear map, then $\Psi_t=\Psi_0\circ P_t$ has coordinate densities $y_{ji}^{(t)}\in A$ satisfying
\begin{equation}\label{eq_haagerup_coordinate_density}
 \Psi_t(a)_{ij}=\tau(a y_{ji}^{(t)}),\qquad a\in A,
\end{equation}
given by the norm-convergent series
\begin{equation}\label{eq_haagerup_density_series}
 y_{ji}^{(t)}=
 \sum_{r=0}^{\infty}e^{-tr}
 \sum_{|g|=r}\Psi_0(\lambda_g)_{ij}\lambda_{g^{-1}}.
\end{equation}
If $\Psi_0$ is unital and positive and has no positive extension to $B(\ell^2(\F_2))$, then the same is true of $\Psi_t$ for every sufficiently small $t>0$.
\end{lemma}

\begin{proof}
Haagerup proved in \cite[Lemmas~1.1 and~1.2]{Haagerup_MAP} that the maps $P_t$ are ucp for all $t>0$. Since they are contractions and converge to the identity on $\C[\F_2]$, we also have $P_t(a)\to a$ in norm as $t\to0$, for every $a\in A$.

Fix $i,j$, set $c_g=\Psi_0(\lambda_g)_{ij}$ and $s_r=\left(\sum_{|g|=r}|c_g|^2\right)^{1/2}$. By Haagerup's inequality \cite[Lemma~1.4]{Haagerup_MAP}, it follows that for each $r$ we have
\[
s_r^2=\left|\Psi_0\left(\sum_{|g|=r}\overline{c_g}\lambda_g\right)_{ij}\right|\le\|\Psi_0\|\left\|\sum_{|g|=r}\overline{c_g}\lambda_g\right\|\le\|\Psi_0\|(r+1)s_r.
\]
Thus $s_r\le\|\Psi_0\|(r+1)$, including when $s_r=0$. Applying the same inequality to the inverse words, it follows that
\[
 \left\|\sum_{|g|=r}c_g\lambda_{g^{-1}}\right\|\le(r+1)s_r\le\|\Psi_0\|(r+1)^2.
\]
Since $\sum_{r\ge0}e^{-tr}(r+1)^2<\infty$, the series in \eqref{eq_haagerup_density_series} converges in the norm of $A$. For $h\in\F_2$, the identity $\tau(\lambda_h\lambda_{g^{-1}})=\delta_{h,g}$ implies that $\tau(\lambda_h y_{ji}^{(t)})=e^{-t|h|}\Psi_0(\lambda_h)_{ij}=\Psi_t(\lambda_h)_{ij}$. Continuity and density of the group algebra prove \eqref{eq_haagerup_coordinate_density}.

For the last assertion, unitality and positivity are preserved by composition with $P_t$. If positive extensions existed for arbitrarily small $t>0$, choose $t_j\to0$ and positive extensions $\widetilde\Psi_{t_j}\colon B(\ell^2(\F_2))\to M_m(\C)$. These extensions are unital and have norm one. By pointwise weak$^*$ compactness, a subnet converges to a unital positive map $\widetilde\Psi$. Since $\Psi_{t_j}\to\Psi_0$ pointwise in norm on $A$, this limit extends $\Psi_0$, a contradiction. Thus every sufficiently small $t>0$ has the required property.
\end{proof}

In particular, the same calculation with $m=1$ shows that every $f\in A^*$ and $t>0$ admit a unique $d_{f,t}\in A$ such that $f(P_t(a))=\tau(a d_{f,t})$ for all $a\in A$. Uniqueness follows from faithfulness of $\tau$. The lemma applies this regularization directly to the coordinate functionals needed below.

We shall use the following trace adjoints.

\begin{lemma}[Trace adjoints]\label{lemma_finite_trace_adjoints}
Let $N$ be a finite von Neumann algebra with faithful normal tracial state $\tau$, and let $T\colon M_m(\C)\to N$ be linear. There is a unique bounded normal map $T^\dagger\colon N\to M_m(\C)$ satisfying
\begin{equation}\label{eq_trace_adjoint_pairing}
 \Tr_m(T^\dagger(a)b)=\tau(aT(b)),
 \qquad a\in N,\ b\in M_m(\C).
\end{equation}
The map $T^\dagger$ is defined by
\begin{equation}\label{eq_trace_adjoint_coordinates}
 T^\dagger(a)_{ij}=\tau(aT(E_{ji})).
\end{equation}
The map $T^\dagger$ is positive if and only if $T$ is positive, and completely positive if and only if $T$ is completely positive.

Similarly, for a linear map $\theta\colon M_m(\C)\to M_k(\C)$, define its matrix trace adjoint $\theta^\dagger\colon M_k(\C)\to M_m(\C)$ using the unnormalized traces: $\Tr_m(\theta^\dagger(c)b)=\Tr_k(c\theta(b))$. Positivity and complete positivity are likewise preserved by this adjoint, and
\begin{equation}\label{eq_trace_adjoint_composition}
 (T\circ\theta^\dagger)^\dagger=\theta\circ T^\dagger.
\end{equation}
\end{lemma}

\begin{proof}
Formula \eqref{eq_trace_adjoint_coordinates} proves existence, uniqueness, boundedness and normality: multiplication by a fixed element of $N$ followed by $\tau$ is a normal functional. For $r\ge1$, $u\in N\otimes M_r(\C)$ and $v\in M_m(\C)\otimes M_r(\C)$, expanding the two matrix traces shows that
\[
(\Tr_m\otimes\Tr_r)\bigl((T^\dagger\otimes\id_r)(u)v\bigr)=(\tau\otimes\Tr_r)\bigl(u(T\otimes\id_r)(v)\bigr).
\]
For a faithful finite trace $\sigma$, an element $z$ is positive if and only if $\sigma(zw)\ge0$ for every positive $w$. Indeed, this condition first forces $z$ to be self-adjoint, and then testing against its negative part forces that part to vanish. Applying this observation to the two matrix traces shows that $T$ is $r$-positive if and only if $T^\dagger$ is $r$-positive. Taking $r=1$ or all $r$ proves the assertions. The same argument works for matrix algebras with their unnormalized traces. Finally, \eqref{eq_trace_adjoint_composition} follows by applying the defining pairings successively.
\end{proof}

\begin{thm}\label{thm_free_group_domain}\label{cor_further_counterexamples}
There are $m\ge2$ and a ucp map $\Phi\colon C_r^*(\F_2)\to M_m(\C)$ such that $\Phi\in\EB^+(C_r^*(\F_2),M_m(\C))\setminus\EB(C_r^*(\F_2),M_m(\C))$. The same assertion, with the same $m$, holds with $C_r^*(\F_2)$ replaced by any unital $C^*$-algebra $B$ containing a relatively weakly injective unital copy of $C_r^*(\F_2)$. For each such $B$,
\[
    \Hcl(B,M_m(\C))=\EB(B,M_m(\C))\subsetneq\EB^+(B,M_m(\C)).
\]
\end{thm}

\begin{proof}
Put $A=C_r^*(\F_2)$, $N=L(\F_2)$ and $D=B(\ell^2(\F_2))$, and let $\tau$ denote the canonical faithful normal tracial state on $N$. By Theorem~\ref{thm_RobertsonSmith_nonextension}, with $k=1$, and Lemma~\ref{lemma_haagerup_coordinate_densities}, there exist $m\ge2$ and a unital positive map $\Psi\colon A\to M_m(\C)$ which has no positive extension to $D$ and has densities $y_{ij}\in A$ such that
\begin{equation}\label{eq_counterexample_psi_densities}
 \Psi(a)_{ij}=\tau(a y_{ji}),\qquad a\in A.
\end{equation}

By non-extendibility of $\Psi$, there is
$x_0\in(D^+\otimes M_m(\C)^+)\cap(A\otimes M_m(\C))$ such that $\widehat\Psi(x_0)<0$. Otherwise $\widehat\Psi$ would be positive on the intersection cone. Equip $(A\otimes M_m(\C))_{sa}$ with this inherited cone. By Lemma~\ref{lemma_order_unit_sep_cone}, it is an Archimedean order-unit subspace of $((D\otimes M_m(\C))_{sa},D^+\otimes M_m(\C)^+)$, with common order unit $e=1_A\otimes I_m$. Lemma~\ref{lemma_order_unit_extension} would extend $\widehat\Psi$ to a functional nonnegative on $D^+\otimes M_m(\C)^+$. The corresponding map $D\to M_m(\C)$ would be a positive extension of $\Psi$ by Lemma~\ref{lemma_positive_maps_hat}, a contradiction.

Since $\widehat\Psi(e)=1$, choose $0<\delta<-\widehat\Psi(x_0)$ and put $x=x_0+\delta e$. Then
\begin{equation}\label{eq_counterexample_x}
 x\in(D^+\otimes M_m(\C)^+)\cap(A\otimes M_m(\C)),
 \qquad x\ge\delta e,\qquad\widehat\Psi(x)<0.
\end{equation}
As in our answer to the question of Musat and R\o rdam (Corollary~\ref{cor_free_group_cone_failure}), $x$ is separable in $D\otimes M_m(\C)$ and entangled in $A\otimes M_m(\C)$. The latter follows from \eqref{eq_counterexample_x}, since $\widehat\Psi$ is nonnegative on $A^+\otimes M_m(\C)^+$ by Lemma~\ref{lemma_positive_maps_hat}.

Write $x=\sum_{i,j}x_{ij}\otimes E_{ij}$ and define $\Gamma_x\colon M_m(\C)\to A$ by $\Gamma_x(E_{ij})=x_{ij}$. Its Choi matrix is $x$, so $\Gamma_x$ is completely positive. Regard $\Gamma_x$ also as a map into $N$, and take its trace adjoint $F_x=\Gamma_x^\dagger\colon N\to M_m(\C)$, defined by $F_x(a)_{ij}=\tau(a x_{ji})$. Lemma~\ref{lemma_finite_trace_adjoints} shows that $F_x$ is normal and completely positive. Moreover, we also have $h=F_x(1_N)=\bigl((\tau\otimes\id_m)(x)\bigr)^T\ge\delta I_m$.
Consequently
\begin{equation}\label{eq_counterexample_phi}
 \Phi(a)=h^{-1/2}F_x(a)h^{-1/2},\qquad a\in A,
\end{equation}
defines a ucp map $A\to M_m(\C)$.

To prove that $\Phi$ is $\EB^+$, fix a positive map $\theta\colon M_m(\C)\to M_k(\C)$. Then its trace adjoint $\theta^\dagger$ is also positive. We first claim that $\Gamma_x\circ\theta^\dagger$ is completely positive. Indeed, we may approximate $x$ in norm by elements $z_\alpha=\sum_\ell d_{\alpha,\ell}\otimes q_{\alpha,\ell}$ in $D^+\odot M_m(\C)^+$. Each of them corresponds to a map $\Gamma_{z_\alpha}\colon M_m(\C)\to D$, defined by $\Gamma_{z_\alpha}(b)=\sum_\ell\Tr_m(q_{\alpha,\ell}^T b)d_{\alpha,\ell}$. Note that each functional $c\mapsto\Tr_m(q_{\alpha,\ell}^T\theta^\dagger(c))$ is positive, and hence, $\Gamma_{z_\alpha}\circ\theta^\dagger$ is completely positive. Norm convergence of Choi matrices implies norm convergence of the maps, so $\Gamma_x\circ\theta^\dagger$ is completely positive into $D$. Its range lies in $A$, whose matrix orders are inherited from $D$, so it is completely positive into $A$, and hence into $N$.

By Lemma~\ref{lemma_finite_trace_adjoints}, the map $\theta\circ F_x=(\Gamma_x\circ\theta^\dagger)^\dagger$ is completely positive. Applying this to $b\mapsto\theta(h^{-1/2}bh^{-1/2})$ shows that $\theta\circ\Phi$ is completely positive. Consequently, $\Phi\in\EB^+(A,M_m(\C))$ by the positive-map criterion in Proposition~\ref{prop_EBfp_positive_composition}.

It remains to show that $\Phi$ is not $\EB$. Put $y=\sum_{i,j}y_{ij}\otimes E_{ij}$ and define $\Gamma_y\colon M_m(\C)\to A$ by $\Gamma_y(E_{ij})=y_{ij}$. By Equation~\eqref{eq_counterexample_psi_densities}, it follows that
\begin{equation}\label{eq_counterexample_gamma_y_pairing}
 \tau(a\Gamma_y(b))=\Tr_m(\Psi(a)b),
 \qquad a\in A,\ b\in M_m(\C).
\end{equation}
For $a\in A^+$ and $b\in M_m(\C)^+$, the right-hand side is nonnegative. Faithfulness of $\tau$ therefore implies $\Gamma_y(b)\ge0$, by the trace-positivity test used in Lemma~\ref{lemma_finite_trace_adjoints}. Thus $\Gamma_y$ is positive and $y=y^*$. For every state $\rho\in S(A)$, the matrix $[\rho(y_{ij})]$ is positive, since it is the Choi matrix of the positive functional $\rho\circ\Gamma_y$. It follows that every product state, and hence every separable state, is nonnegative on $y$.

On the other hand, with $H=m^{-1}\sum_{i,j}E_{ij}\otimes E_{ij}$ and $\rho_H$ as in Lemma~\ref{lemma_hat_max_entangled}, it follows that
\begin{equation}\label{eq_counterexample_negative_pairing}
 \rho_H\bigl((F_x\otimes\id_m)(y)\bigr)=\frac1m\sum_{i,j}\tau(y_{ij}x_{ji})=\frac1m\sum_{i,j}\tau(x_{ij}y_{ji})=\widehat\Psi(x)<0.
\end{equation}
Define a state on $M_m(\C)\otimes M_m(\C)$ by normalization: $\omega(Z)=\frac{\rho_H\bigl((h^{1/2}\otimes I_m)Z(h^{1/2}\otimes I_m)\bigr)}{\rho_H(h\otimes I_m)}$. The denominator is $\Tr_m(h)/m>0$. By \eqref{eq_counterexample_phi} and \eqref{eq_counterexample_negative_pairing}, it follows that
\[
 \bigl(\omega\circ(\Phi\otimes\id_m)\bigr)(y)
 =\frac{\widehat\Psi(x)}{\rho_H(h\otimes I_m)}<0.
\]
Hence, this pull-back state is not separable, proving $\Phi\notin\EB(A,M_m(\C))$.

Suppose now that $i\colon A\to B$ is a relatively weakly injective unital inclusion, and choose a ucp map $E\colon B\to A^{**}$ with $E\circ i=\iota_A$. For the channel $\Phi$ constructed above, Proposition~\ref{prop_bidual_EBplus} and Lemma~\ref{lemma_composition} imply that $\widetilde\Phi=\Phi^{**}\circ E$ belongs to $\EB^+(B,M_m(\C))$. Since $\widetilde\Phi\circ i=\Phi$, permanence under precomposition shows that $\widetilde\Phi$ cannot belong to $\EB(B,M_m(\C))$.

The equality follows from the matrix-codomain theorem of Li--Wu and Kuramochi (Theorem~\ref{thm_matrix_EB}), and the inclusion from Proposition~\ref{prop_basic_abelian_implications}. The constructed channel makes the inclusion strict.
\end{proof}

In particular, both separations hold for $B=C_r^*(G)$ whenever the discrete group $G$ contains $\F_2$. The subgroup inclusion has a ucp conditional expectation: compression to $\ell^2(\F_2)$ sends $\lambda_g$ to $\lambda_g$ for $g\in\F_2$ and to zero otherwise. Both separations also hold for $B=C_r^*(\F_2)\otimes D$, for any unital $C^*$-algebra $D$, since $\id\otimes\rho$, with $\rho\in S(D)$, retracts the canonical copy of $C_r^*(\F_2)$.

Neither construction specifies the matrix size or the coefficients of the channel.

Theorem~\ref{thm_free_group_matrix_domain} illustrates a general fact. If the inclusion $\EB(A,B)\subseteq\EB^+(A,B)$ fails for some $A$, it already fails for a matrix algebra in place of $A$.

\begin{cor}\label{cor_extension_EB}
Let $B$ be a unital $C^*$-subalgebra of $B(H)$. The following conditions are equivalent.
\begin{enumerate}
    \item $\EB(A,B)\subseteq\EB^+(A,B)$ for every unital $C^*$-algebra $A$.
    \item $\EB(M_n(\C),B)\subseteq\EB^+(M_n(\C),B)$ for every $n\ge1$.
    \item For every $n\ge1$, each positive map $B\to M_n(\C)$ has a positive extension to $B(H)$.
\end{enumerate}
\end{cor}

\begin{proof}
Clearly (i) implies (ii). If a positive map $B\to M_n(\C)$ has no positive extension to $B(H)$, there is a channel in $\EB(M_n(\C),B)\setminus\EB^+(M_n(\C),B)$ by Proposition~\ref{prop_nonextension_counterexamples}(ii). This proves that (ii) implies (iii).

Assume (iii) and let $\Phi\in\EB(A,B)$. Viewed as a map into $B(H)$, $\Phi$ belongs to $\EB^+(A,B(H))$ by Kuramochi's Lemma~\ref{lemma_EB_gets_inherited} and Corollary~\ref{cor_BH_EB_EBplus}. For $n\ge1$ and $x\in(A\otimes M_n(\C))^+$, the element $(\Phi\otimes\id_n)(x)$ is therefore separable in $B(H)\otimes M_n(\C)$. By (iii) and Proposition~\ref{prop_positive_extension_cone_intersection}, it is separable in $B\otimes M_n(\C)$. Thus $\Phi\in\EB^+(A,B)$ by Proposition~\ref{prop_elementwise_matrix_test}.
\end{proof}

\section{Further questions}\label{sec_open}\label{sec_matrix_EBp}

We ask whether the equalities in parts~(ii) and~(iii) of Theorem~\ref{thm_intro_main} characterize the WEP of the codomain and nuclearity of the domain, respectively.

\begin{question}\label{q_WEP_converse}
If $\Hcl(A,B)=\EB(A,B)$ for every $A$, must $B$ have the WEP?
\end{question}

\begin{question}\label{q_nuclearity_converse}
If $\Hcl(A,B)=\EB^+(A,B)$ for every $B$, must $A$ be nuclear?
\end{question}

For a fixed pair, neither converse holds in general, since every channel $\C\to B$ or $A\to\C$ has Holevo form with a single summand. One may ask whether it suffices to let $A$ in Question~\ref{q_WEP_converse} and $B$ in Question~\ref{q_nuclearity_converse} range over the matrix algebras.

For a discrete group $G$, the WEP and nuclearity of $C_r^*(G)$ each characterize amenability (Lance \cite[Theorem~4.2 and its proof]{Lance_WEP}). In view of Lemma~\ref{lemma_matrix_domain_EBfp_holevo} and Theorem~\ref{thm_matrix_EB}, we ask whether nonamenability alone suffices for each separation.

If $G$ contains a copy of $\F_2$, both channels below exist by Theorems~\ref{thm_free_group_matrix_domain} and~\ref{thm_free_group_domain}.

\begin{question}\label{q_group_into}
If $G$ is nonamenable, does there exist a channel $M_n(\C)\to C_r^*(G)$ in $\EB\setminus\EB^+$ for some $n\ge2$?
\end{question}

\begin{question}\label{q_group_from}
If $G$ is nonamenable, does there exist a channel $C_r^*(G)\to M_n(\C)$ in $\EB^+\setminus\EB$ for some $n\ge2$?
\end{question}


\begin{thebibliography}{99}
\setlength{\itemsep}{2pt plus 1pt minus 1pt}
\raggedright

\bibitem{Alfsen}
E.~M. Alfsen,
\emph{Compact Convex Sets and Boundary Integrals},
Ergebnisse der Mathematik und ihrer Grenzgebiete, Band 57,
Springer-Verlag, New York-Heidelberg, 1971.

\bibitem{ArchboldBatty}
R.~J.~Archbold and C.~J.~K.~Batty,
\emph{$C^*$-tensor norms and slice maps},
J. London Math. Soc. (2) \textbf{22} (1980), no.~1, 127--138.

\bibitem{Arveson_subalgebras}
W.~B. Arveson,
\emph{Subalgebras of $C^*$-algebras},
Acta Math. \textbf{123} (1969), 141--224.

\bibitem{BalasubramanianHotwani}
S.~Balasubramanian and N.~Hotwani,
\emph{$C^*$-extreme entanglement breaking maps on operator systems},
Linear Algebra Appl. \textbf{685} (2024), 182--213.

\bibitem{BO}
N.~P. Brown and N.~Ozawa,
\emph{$C^*$-algebras and finite-dimensional approximations},
Graduate Studies in Mathematics, vol.~88,
American Mathematical Society, Providence, RI, 2008.

\bibitem{CDPR_extendibility_of_positive_maps}
G.~Chiribella, K.~R. Davidson, V.~I. Paulsen, and M.~Rahaman,
\emph{Counterexamples to the extendibility of positive unital norm-one maps},
Linear Algebra Appl. \textbf{663} (2023), 102--115.

\bibitem{Choi_cp}
M.-D.~Choi,
\emph{Completely positive linear maps on complex matrices},
Linear Algebra Appl. \textbf{10} (1975), no.~3, 285--290.

\bibitem{Effros_Haagerup_lifting_1985}
E.~G. Effros and U.~Haagerup,
\emph{Lifting problems and local reflexivity for $C^*$-algebras},
Duke Math. J. \textbf{52} (1985), no.~1, 103--128.

\bibitem{Haagerup_MAP}
U.~Haagerup,
\emph{An example of a non nuclear $C^*$-algebra, which has the metric approximation property},
Invent. Math. \textbf{50} (1979), no.~3, 279--293.

\bibitem{Holevo_infinite_EB}
A.~S. Holevo,
\emph{Entanglement-breaking channels in infinite dimensions},
Problems Inform. Transmission \textbf{44} (2008), no.~3, 171--184.

\bibitem{HolevoShirokovWerner}
A.~S. Holevo, M.~E. Shirokov, and R.~F. Werner,
\emph{Separability and entanglement-breaking in infinite dimensions},
\url{https://arxiv.org/abs/quant-ph/0504204}, 2005.

\bibitem{HHH_separability}
M.~Horodecki, P.~Horodecki, and R.~Horodecki,
\emph{Separability of mixed states: necessary and sufficient conditions},
Phys. Lett. A \textbf{223} (1996), no.~1--2, 1--8.

\bibitem{HSR_finite_EB}
M.~Horodecki, P.~W. Shor, and M.~B. Ruskai,
\emph{Entanglement breaking channels},
Rev. Math. Phys. \textbf{15} (2003), no.~6, 629--641.

\bibitem{Horodecki_PPT}
P.~Horodecki,
\emph{Separability criterion and inseparable mixed states with positive partial transposition},
Phys. Lett. A \textbf{232} (1997), no.~5, 333--339.

\bibitem{Jamiolkowski}
A.~Jamio\l kowski,
\emph{Linear transformations which preserve trace and positive semidefiniteness of operators},
Rep. Math. Phys. \textbf{3} (1972), no.~4, 275--278.

\bibitem{JolissaintValette}
P.~Jolissaint and A.~Valette,
\emph{Normes de Sobolev et convoluteurs born\'es sur $L^2(G)$},
Ann. Inst. Fourier (Grenoble) \textbf{41} (1991), no.~4, 797--822.

\bibitem{Kirchberg_nonsemisplit}
E.~Kirchberg,
\emph{On non-semisplit extensions, tensor products and exactness of group $C^*$-algebras},
Invent. Math. \textbf{112} (1993), no.~3, 449--489.

\bibitem{Kuramochi}
Y.~Kuramochi,
\emph{Entanglement-breaking channels with general outcome operator algebras},
J. Math. Phys. \textbf{59} (2018), 102206.

\bibitem{Lance_WEP}
E.~C. Lance,
\emph{On nuclear $C^*$-algebras},
J. Funct. Anal. \textbf{12} (1973), 157--176.

\bibitem{LiWu}
X.~Li and W.~Wu,
\emph{Completely positive linear maps on maximal and minimal operator system structures},
Operators and Matrices \textbf{8} (2014), no.~4, 1065--1078.

\bibitem{MillerOlkiewicz}
M.~Miller and R.~Olkiewicz,
\emph{Horodeckis criterion of separability of mixed states in von Neumann and $C^*$-algebras},
Infin. Dimens. Anal. Quantum Probab. Relat. Top. \textbf{17} (2014), no.~4, 1450028, 15 pp.

\bibitem{MusatRordam}
M.~Musat and M.~R\o rdam,
\emph{Entanglement in $C^*$-algebras: tensor products of state spaces},
J. Funct. Anal. \textbf{292} (2027), no.~6, 111777.

\bibitem{Ozawa_QWEP}
N.~Ozawa,
\emph{About the QWEP conjecture},
Internat. J. Math. \textbf{15} (2004), no.~5, 501--530.

\bibitem{PaulsenTodorovTomforde}
V.~I.~Paulsen, I.~G.~Todorov and M.~Tomforde,
\emph{Operator system structures on ordered spaces},
Proc. Lond. Math. Soc. (3) \textbf{102} (2011), no.~1, 25--49.

\bibitem{PaulsenTomforde}
V.~I.~Paulsen and M.~Tomforde,
\emph{Vector spaces with an order unit},
Indiana Univ. Math. J. \textbf{58} (2009), no.~3, 1319--1359.

\bibitem{RW}
M.~Rahaman and M.~Wasilewski,
\emph{Separable neighbourhood of identity in $C^*$-algebras},
\url{https://arxiv.org/abs/2603.29556}, 2026.

\bibitem{Robertson_nonextension}
A.~G.~Robertson,
\emph{A non-extendible positive map on the reduced $C^*$-algebra of a free group},
Bull. London Math. Soc. \textbf{18} (1986), no.~4, 389--391.

\bibitem{RobertsonSmith}
A.~G.~Robertson and R.~R.~Smith,
\emph{Liftings and extensions of maps on $C^*$-algebras},
J. Operator Theory \textbf{21} (1989), no.~1, 117--131.

\bibitem{Stormer_separable}
E.~St\o rmer,
\emph{Separable states and positive maps},
J. Funct. Anal. \textbf{254} (2008), no.~8, 2303--2312.

\bibitem{Stormer_separable_II}
E.~St\o rmer,
\emph{Separable states and positive maps II},
Math. Scand. \textbf{105} (2009), no.~2, 188--198.

\bibitem{Stormer_extension_positive_maps}
E.~St\o rmer,
\emph{Extension of positive maps},
Math. Scand. \textbf{126} (2020), no.~2, 256--258.

\bibitem{Takesaki}
M.~Takesaki,
\emph{Theory of operator algebras. I}, 
Springer-Verlag, New York-Heidelberg, 1979.

\end{thebibliography}
\end{document}